\documentclass[11pt]{amsart}
\usepackage[T1]{fontenc}
\usepackage[utf8]{inputenc}
\usepackage{lmodern}
\usepackage{amsmath,amssymb,mathtools}
\usepackage[a4paper,margin=28mm]{geometry}
\usepackage{microtype}
\usepackage[shortlabels]{enumitem}
\usepackage{tikz}
\usetikzlibrary{calc,arrows.meta,decorations.pathreplacing}
\usepackage[hidelinks]{hyperref}

\newtheorem{theorem}{Theorem}[section]
\newtheorem{proposition}[theorem]{Proposition}
\newtheorem{lemma}[theorem]{Lemma}
\newtheorem{corollary}[theorem]{Corollary}

\theoremstyle{definition}
\newtheorem{definition}[theorem]{Definition}

\newtheorem{problem}[theorem]{Problem}
\newtheorem{question}[theorem]{Question}
\theoremstyle{remark}
\newtheorem{remark}[theorem]{Remark}
\numberwithin{equation}{section}

\newcommand{\Z}{\mathbb Z}

\newcommand{\R}{\mathbb R}
\newcommand{\doi}[1]{\href{https://doi.org/#1}{doi:\,#1}}
\newcommand{\Zk}{\Z_k}
\newcommand{\ones}{\mathbf 1}
\newcommand{\res}[2]{\langle #1\rangle_{#2}}
\newcommand{\AP}{A}
\newcommand{\Lam}{\Lambda_k}
\newcommand{\cond}{\textup{(C$_k$)}}
\DeclareMathOperator{\rad}{rad}
\DeclareMathOperator{\lcm}{lcm}

\tikzset{
  gridc/.style={black!12,line width=0.3pt},
  voice/.style={black!45,line width=0.6pt},
  dotc/.style={black},
}

\title[Perfect rhythmic tilings]{Perfect rhythmic tilings}

\author[H. Grochowski]{Hubert Grochowski}
\address{Faculty of Mathematics and Information Science,
Warsaw University of Technology, 00-662 Warsaw, Poland}
\email{hubert.grochowski@pw.edu.pl}

\author[J. Grytczuk]{Jaros\l aw Grytczuk}
\address{Faculty of Mathematics and Information Science,
Warsaw University of Technology, 00-662 Warsaw, Poland}
\email{jaroslaw.grytczuk@pw.edu.pl}

\author[J. Przyby\l o]{Jakub Przyby\l o}
\address{AGH University of Krakow, al.~A.~Mickiewicza 30,
30-059 Krakow, Poland}
\email{jakubprz@agh.edu.pl}

\date{}

\begin{document}

\begin{abstract}
A perfect rhythmic tiling, in the sense of Tom Johnson, is a partition of $\{1,\ldots,kn\}$ into $n$ arithmetic progressions of length $k$ with pairwise distinct positive common differences. Johnson asked whether such tilings exist for quintuplets and sextuplets. We prove that for every fixed $k\ge 2$ such tilings exist for all sufficiently large $n$, answering a question of Alon, Dębski, Grytczuk and Przybyło, that was open even for $k=3$. More generally, for every $k\ge 2$ there is an $\varepsilon>0$ such that, for all sufficiently large $n$, an $n$-element set $D\subseteq\{1,\ldots,\lfloor(1+\varepsilon)n\rfloor\}$ is the set of differences of such a tiling if and only if, for every prime power $p^j$ dividing $k$ with $j\ge 1$, the number of elements of $D$ divisible by $p^j$ is divisible by $p$. For all large $n$ we determine the least possible largest difference. It equals $n$ plus an explicit periodic correction bounded by $B_k=\max_{p^a\parallel k} a(p-1)$, and this bound is sharp. We also prove that Langford and Skolem-type sequences of every fixed multiplicity $k$ exist for all sufficiently large admissible orders. For $k=3$ this establishes Levine's 1968 conjecture on perfect $3$-sequences for all large orders. For $k=2$ we confirm Nordh's conjecture on perfect Skolem sets for all $n$-element sets $D$ in the above range with $n$ large. The natural analogue based on congruence and density conditions fails for every $k\ge 3$. Finally, for all sufficiently large $n$ we determine the length of the shortest interval containing pairwise disjoint $k$-term progressions with differences $1,\ldots,n$, sharpening an asymptotic result of Mao, Wang, Wei and Yang. The proof combines explicit harmonic weights, Kahn's matching theorem, absorbers built on Montgomery's robust bipartite graphs and a lattice of residue profiles.
\end{abstract}

\maketitle

\section{Introduction}\label{sec:intro}

\subsection{Johnson's puzzle}
For a real number $x\ge0$ let $[x]=\{m\in\Z:1\le m\le x\}$, so that
$[m]=\{1,2,\dots,m\}$ for a positive integer $m$, and for integers $a\le b$
let $[a,b]=\{a,a+1,\dots,b\}$. Throughout, $k\ge 2$ is an integer, and
for integers $a$ and $d\ge 1$ we write
\[
  \AP(a,d)=\{a,\;a+d,\;a+2d,\;\dots,\;a+(k-1)d\}
\]
for the $k$-term arithmetic progression with \emph{first term} $a$ and
\emph{difference} $d$. All differences are positive.

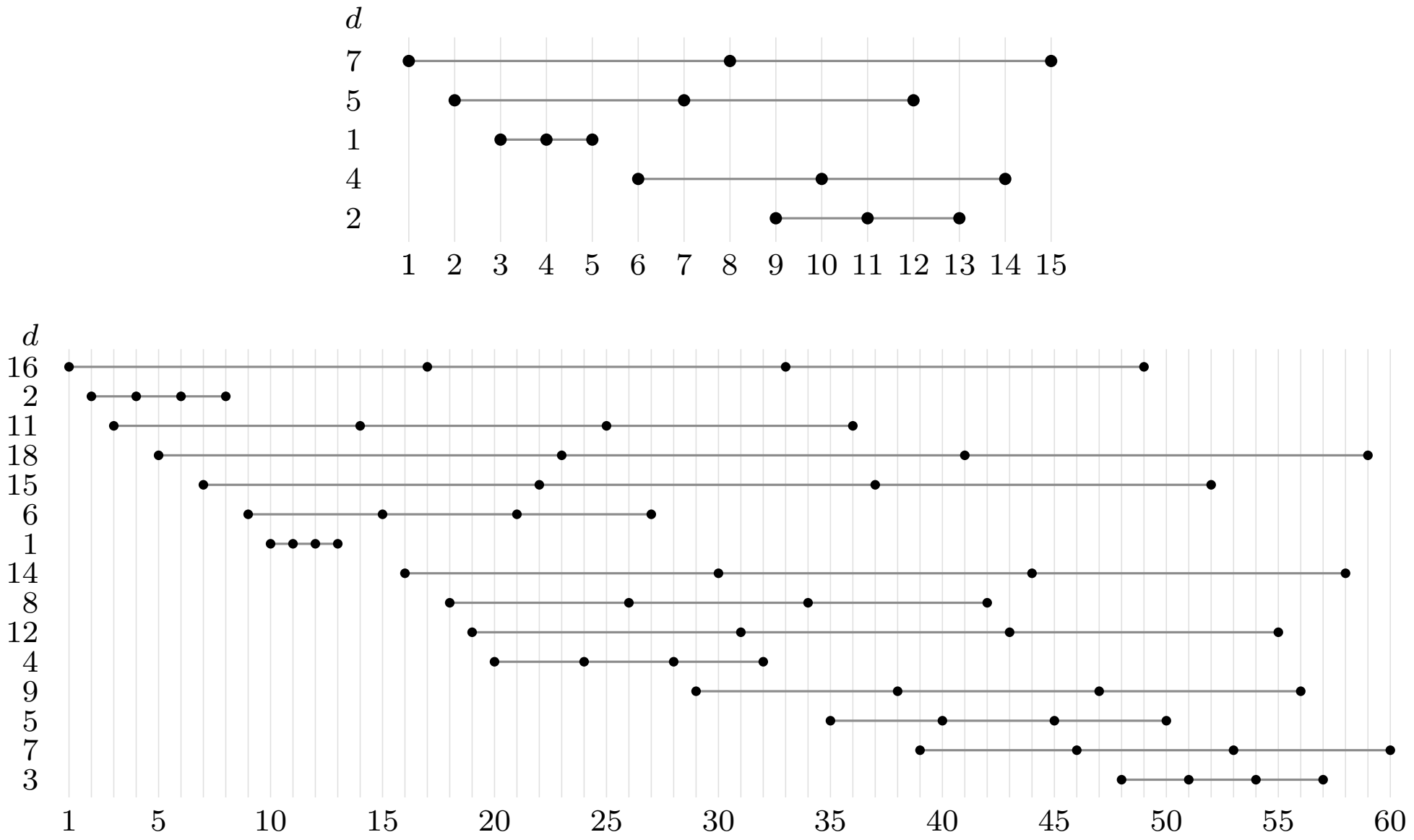
\begin{figure}[ht]
\centering
\begin{tikzpicture}[x=0.42cm,y=0.36cm]
\foreach \i in {1,...,15} \draw[gridc] (\i,0.4) -- (\i,5.6);
\draw[voice] (1,5) -- (15,5);
\foreach \x in {1,8,15} \fill[dotc] (\x,5) circle (1.6pt);
\node[left,font=\scriptsize] at (0.3,5) {$7$};
\draw[voice] (2,4) -- (12,4);
\foreach \x in {2,7,12} \fill[dotc] (\x,4) circle (1.6pt);
\node[left,font=\scriptsize] at (0.3,4) {$5$};
\draw[voice] (3,3) -- (5,3);
\foreach \x in {3,4,5} \fill[dotc] (\x,3) circle (1.6pt);
\node[left,font=\scriptsize] at (0.3,3) {$1$};
\draw[voice] (6,2) -- (14,2);
\foreach \x in {6,10,14} \fill[dotc] (\x,2) circle (1.6pt);
\node[left,font=\scriptsize] at (0.3,2) {$4$};
\draw[voice] (9,1) -- (13,1);
\foreach \x in {9,11,13} \fill[dotc] (\x,1) circle (1.6pt);
\node[left,font=\scriptsize] at (0.3,1) {$2$};
\node[left,font=\scriptsize] at (0.3,6.1) {$d$};
\node[below,font=\scriptsize] at (1,0.45) {$1$};
\node[below,font=\scriptsize] at (1,0.45) {$1$};
\node[below,font=\scriptsize] at (2,0.45) {$2$};
\node[below,font=\scriptsize] at (3,0.45) {$3$};
\node[below,font=\scriptsize] at (4,0.45) {$4$};
\node[below,font=\scriptsize] at (5,0.45) {$5$};
\node[below,font=\scriptsize] at (6,0.45) {$6$};
\node[below,font=\scriptsize] at (7,0.45) {$7$};
\node[below,font=\scriptsize] at (8,0.45) {$8$};
\node[below,font=\scriptsize] at (9,0.45) {$9$};
\node[below,font=\scriptsize] at (10,0.45) {$10$};
\node[below,font=\scriptsize] at (11,0.45) {$11$};
\node[below,font=\scriptsize] at (12,0.45) {$12$};
\node[below,font=\scriptsize] at (13,0.45) {$13$};
\node[below,font=\scriptsize] at (14,0.45) {$14$};
\node[below,font=\scriptsize] at (15,0.45) {$15$};
\end{tikzpicture}

\par\medskip
\begin{tikzpicture}[x=0.205cm,y=0.27cm]
\foreach \i in {1,...,60} \draw[gridc] (\i,0.4) -- (\i,15.6);
\draw[voice] (1,15) -- (49,15);
\foreach \x in {1,17,33,49} \fill[dotc] (\x,15) circle (1.25pt);
\node[left,font=\scriptsize] at (0.3,15) {$16$};
\draw[voice] (2,14) -- (8,14);
\foreach \x in {2,4,6,8} \fill[dotc] (\x,14) circle (1.25pt);
\node[left,font=\scriptsize] at (0.3,14) {$2$};
\draw[voice] (3,13) -- (36,13);
\foreach \x in {3,14,25,36} \fill[dotc] (\x,13) circle (1.25pt);
\node[left,font=\scriptsize] at (0.3,13) {$11$};
\draw[voice] (5,12) -- (59,12);
\foreach \x in {5,23,41,59} \fill[dotc] (\x,12) circle (1.25pt);
\node[left,font=\scriptsize] at (0.3,12) {$18$};
\draw[voice] (7,11) -- (52,11);
\foreach \x in {7,22,37,52} \fill[dotc] (\x,11) circle (1.25pt);
\node[left,font=\scriptsize] at (0.3,11) {$15$};
\draw[voice] (9,10) -- (27,10);
\foreach \x in {9,15,21,27} \fill[dotc] (\x,10) circle (1.25pt);
\node[left,font=\scriptsize] at (0.3,10) {$6$};
\draw[voice] (10,9) -- (13,9);
\foreach \x in {10,11,12,13} \fill[dotc] (\x,9) circle (1.25pt);
\node[left,font=\scriptsize] at (0.3,9) {$1$};
\draw[voice] (16,8) -- (58,8);
\foreach \x in {16,30,44,58} \fill[dotc] (\x,8) circle (1.25pt);
\node[left,font=\scriptsize] at (0.3,8) {$14$};
\draw[voice] (18,7) -- (42,7);
\foreach \x in {18,26,34,42} \fill[dotc] (\x,7) circle (1.25pt);
\node[left,font=\scriptsize] at (0.3,7) {$8$};
\draw[voice] (19,6) -- (55,6);
\foreach \x in {19,31,43,55} \fill[dotc] (\x,6) circle (1.25pt);
\node[left,font=\scriptsize] at (0.3,6) {$12$};
\draw[voice] (20,5) -- (32,5);
\foreach \x in {20,24,28,32} \fill[dotc] (\x,5) circle (1.25pt);
\node[left,font=\scriptsize] at (0.3,5) {$4$};
\draw[voice] (29,4) -- (56,4);
\foreach \x in {29,38,47,56} \fill[dotc] (\x,4) circle (1.25pt);
\node[left,font=\scriptsize] at (0.3,4) {$9$};
\draw[voice] (35,3) -- (50,3);
\foreach \x in {35,40,45,50} \fill[dotc] (\x,3) circle (1.25pt);
\node[left,font=\scriptsize] at (0.3,3) {$5$};
\draw[voice] (39,2) -- (60,2);
\foreach \x in {39,46,53,60} \fill[dotc] (\x,2) circle (1.25pt);
\node[left,font=\scriptsize] at (0.3,2) {$7$};
\draw[voice] (48,1) -- (57,1);
\foreach \x in {48,51,54,57} \fill[dotc] (\x,1) circle (1.25pt);
\node[left,font=\scriptsize] at (0.3,1) {$3$};
\node[left,font=\scriptsize] at (0.3,16.1) {$d$};
\node[below,font=\scriptsize] at (1,0.45) {$1$};
\node[below,font=\scriptsize] at (5,0.45) {$5$};
\node[below,font=\scriptsize] at (10,0.45) {$10$};
\node[below,font=\scriptsize] at (15,0.45) {$15$};
\node[below,font=\scriptsize] at (20,0.45) {$20$};
\node[below,font=\scriptsize] at (25,0.45) {$25$};
\node[below,font=\scriptsize] at (30,0.45) {$30$};
\node[below,font=\scriptsize] at (35,0.45) {$35$};
\node[below,font=\scriptsize] at (40,0.45) {$40$};
\node[below,font=\scriptsize] at (45,0.45) {$45$};
\node[below,font=\scriptsize] at (50,0.45) {$50$};
\node[below,font=\scriptsize] at (55,0.45) {$55$};
\node[below,font=\scriptsize] at (60,0.45) {$60$};
\end{tikzpicture}
\caption{Two perfect rhythmic tilings drawn as scores: every row is one voice
(a progression), labelled by its difference $d$. Top: the interval $[15]$
tiled by triplets with differences $1,2,4,5,7$. Bottom: the interval $[60]$
tiled by quadruplets, found by Ekhad and Pudwell~\cite{EP04}.}
\label{fig:examples}
\end{figure}

The American composer Tom Johnson, whose minimalist music is often built on
explicit combinatorial structures, described the following puzzle in a
lecture at IRCAM in 2004~\cite{Joh04}; see also~\cite{Joh11,Del04,Dav11}. A line of
$kn$ equally spaced beats is to be divided among $n$ voices. Each voice plays
exactly $k$ notes at a constant tempo, no two voices play at the same tempo,
and every beat is played by exactly one voice. In other words, the interval
$[kn]$ is to be partitioned into $n$ progressions $\AP(a,d)$ with pairwise
distinct differences $d$. Johnson called such a partition a \emph{perfect
rhythmic tiling} (with triplets for $k=3$, quadruplets for $k=4$, and so
on). Figure~\ref{fig:examples} shows a tiling with triplets for $n=5$, the
smallest nontrivial case, and a tiling with quadruplets for $n=15$.

For triplets, perfect tilings exist for $n=5$ and for all
$7\le n\le 19$, and their number grows quickly (there are more than $9\cdot
10^9$ of them for $n=19$)~\cite{OEIS}. For quadruplets the situation is very
different. Erich Neuwirth found that there
are none of length $4n$ with $2\le n\le 7$~\cite{Joh04}, and the first examples, of
length $60$, were found in 2004 by Ekhad and Pudwell~\cite{EP04} and,
independently, by three readers of \emph{Pour la Science} (see~\cite{EP04}).
In a message reproduced in~\cite{EP04}, Johnson then asked:
\emph{are there perfect quintuplet tilings and sextuplet tilings?} The numbers
of perfect tilings with triplets and quadruplets have been computed for small
$n$; see the sequences A261516 and A261517 of the OEIS~\cite{OEIS} and the
work of Davalan~\cite{Dav11}. No explicit nontrivial perfect tiling with
quintuplets or sextuplets seems to be known.

Alon, Dębski, Grytczuk and Przybyło~\cite{ADGP} studied packings of
arithmetic progressions with distinct differences and asked the following
general question (in their notation the roles of $n$ and $k$ are swapped).

\begin{question}[\cite{ADGP}]\label{q:ADGP}
Is it true that for every fixed $k$, perfect rhythmic tilings of $[kn]$ by
$k$-term progressions exist for all sufficiently large $n$?
\end{question}

They noted that the answer is not known even for $k=3$, and the question was
repeated as open in the recent papers~\cite{MWWY,HLZ}. Our first result
answers Question~\ref{q:ADGP} affirmatively, and in particular answers
Johnson's question for every number of notes per voice.

\begin{theorem}\label{thm:johnson}
For every $k\ge 2$ there is $n_0(k)$ such that for every $n\ge n_0(k)$ the
interval $[kn]$ can be partitioned into $n$ arithmetic progressions of length
$k$ with pairwise distinct differences.
\end{theorem}

Theorem~\ref{thm:johnson} contrasts with a classical theorem on covering
systems, due to Mirsky and Newman and found independently by Davenport and
Rado (see~\cite{Erd52,New71}): if the integers are partitioned into finitely
many, at least two, residue classes $a_i\bmod n_i$, then the largest modulus
occurs at least twice. In other words, $\Z$ cannot be partitioned into
finitely many, at least two, infinite arithmetic progressions with pairwise
distinct differences. For finite progressions of a fixed length $k$ the
situation is completely different: by Theorem~\ref{thm:johnson}, such
partitions of $[kn]$ exist for all sufficiently large $n$.

\subsection{The main theorem}
Theorem~\ref{thm:johnson} follows from a characterization of the sets of
differences that can be used. Let $X$ be a finite set of integers and let $D$
be a finite set of positive integers. A \emph{$D$-tiling} of $X$ is a family
$\{\AP(a_d,d):d\in D\}$ of pairwise disjoint progressions whose union is $X$.
If $X$ has a $D$-tiling we say that the pair $(X,D)$ is \emph{tileable}.
Clearly this forces $|X|=k|D|$, and conversely, when $|X|=k|D|$, progressions
$\AP(a_d,d)\subseteq X$ ($d\in D$) covering $X$ are automatically pairwise
disjoint. A perfect rhythmic tiling of $[kn]$ is a $D$-tiling of $[kn]$ for
some $n$-element set $D$.

For a positive integer $q$ and a finite set $D$ of positive integers let
$N_q(D)=|\{d\in D:q\mid d\}|$. We say that $D$ satisfies the
\emph{congruence condition} \cond{} if
\begin{equation}\label{eq:Ck}
  p \mid N_{p^j}(D)\qquad\text{for every prime $p$ and every $j\ge 1$ with
  $p^j\mid k$.}
\end{equation}

\begin{theorem}[Main Theorem]\label{thm:main}
For every $k\ge 2$ there are $\varepsilon=\varepsilon_k>0$ and $n_1(k)$ such
that, for every $n\ge n_1(k)$ and every $n$-element set
$D\subseteq[(1+\varepsilon)n]$, the interval $[kn]$ has a $D$-tiling if and
only if $D$ satisfies \cond. Moreover, the condition \cond{} is necessary for
the existence of a $D$-tiling of $[kn]$ for every $n$ and every $n$-element
set $D$ of positive integers.
\end{theorem}

The necessity of \cond{} is elementary. Special cases of it go back to
Levine~\cite{Lev68}, and it appears in full generality, with a different
proof, in the science fair project of Chen~\cite[Theorem~6]{Che24}; see also
Mata-Montero, Normore and Shalaby~\cite{MNS14}. The content of
Theorem~\ref{thm:main} is the sufficiency. For example, for $k=3$ the
condition says that the number of multiples of $3$ in $D$ is divisible by
$3$, and for $k=4$ it says that both the number of even elements and the
number of multiples of $4$ in $D$ are even. For $k=2$ the condition says
that $D$ has an even number of even elements, which is the classical parity
condition for Skolem-type sequences.

\subsection{The largest difference}
Every difference $d$ in a perfect rhythmic tiling of $[kn]$ satisfies
$(k-1)d\le kn-1$, so the largest difference is less than $kn/(k-1)$. Since
the differences are distinct, it is at least $n$. Let $\ell_k(n)$ denote the
least possible largest difference in a perfect rhythmic tiling of $[kn]$
(and $\ell_k(n)=\infty$ if there is none). For $x\in\Z$ and a prime $p$ we
write $\res{x}{p}\in\{0,1,\dots,p-1\}$ for the residue of $x$ modulo $p$,
and $p^a\,\|\,k$ means that $p^a\mid k$ and $p^{a+1}\nmid k$. For a prime
$p$ with $p^a\,\|\,k$, $a\ge1$, and for integers $m\ge 0$ and
$1\le s\le a$, let
\begin{equation}\label{eq:cps}
  c_{p,s}(m)=
  \begin{cases}
    \lfloor m/p^s\rfloor-\lfloor m/p^{s+1}\rfloor, & s<a,\\
    \lfloor m/p^a\rfloor, & s=a,
  \end{cases}
\end{equation}
be the number of $d\in[m]$ with $\min(\nu_p(d),a)=s$, where $\nu_p(d)$ is the
exponent of $p$ in $d$. Put
\[
  \beta_p(m)=\sum_{s=1}^{a}\res{c_{p,s}(m)}{p},\qquad
  \beta(m)=\max_{p\mid k}\beta_p(m),\qquad
  B_k=\max_{p^a\,\|\,k}a(p-1).
\]

\begin{theorem}\label{thm:largest}
Let $k\ge 2$. For every $n\ge 1$,
\begin{equation}\label{eq:ellformula}
  \ell_k(n)\ \ge\ n+t_k(n),\qquad\text{where}\qquad
  t_k(n)=\min\{t\ge 0:\ t\ge \beta(n+t)\}\le B_k ,
\end{equation}
and equality holds for all sufficiently large $n$. In particular,
$n\le\ell_k(n)\le n+B_k$ for all large $n$. The function $t_k$ is periodic
with period $k\rad(k)$, where $\rad(k)$ is the product of the primes dividing
$k$, and $t_k(n)=B_k$ for infinitely many $n$. Hence the constant $B_k$ in the
bound $\ell_k(n)\le n+B_k$ cannot be decreased.
Moreover, $k\rad(k)$ is the least period of $t_k$.
\end{theorem}

For instance $B_3=B_4=2$, $B_5=4$ and $B_8=3$. Reading $t_k(n)$ off from the
definition gives, for large $n$,
\[
\begin{array}{ll}
k=3: & \ell_3(n)-n=0,0,0,1,1,2,2,2,1 \quad\text{for } n\equiv 0,1,\dots,8 \pmod 9,\\[2pt]
k=4: & \ell_4(n)-n=0,0,1,2,2,1,1,1 \quad\text{for } n\equiv 0,1,\dots,7 \pmod 8,\\[2pt]
k=5: & \ell_5(n)-n=\min\{t\ge0:\ t\ge\res{\lfloor (n+t)/5\rfloor}{5}\}.
\end{array}
\]
For example, $\ell_5(n)=n+2$ for all large $n\equiv 10\pmod{25}$.
In particular, Theorem~\ref{thm:largest} shows that for every $k$ and every
large $n$ the differences of some perfect rhythmic tiling of $[kn]$ can be
taken to be all of $[n]$ except at most $B_k$ elements, together with at most
$B_k$ elements of $[n+1,n+B_k]$.

\subsection{Langford and Skolem sequences}
For integers $k\ge 2$, $\delta\ge 1$ and $n\ge 1$, a \emph{generalized
Langford sequence of multiplicity $k$, defect $\delta$ and order $n$} is a
sequence of length $kn$ in which every $j\in[\delta,\delta+n-1]$ occurs
exactly $k$ times and any two consecutive occurrences of $j$ are at distance
$j$. Equivalently, it is a $D$-tiling of $[kn]$ with
$D=[\delta,\delta+n-1]$: the positions of the symbol $j$ form the
progression with difference $j$. For $\delta=1$ these are the
\emph{Skolem-type sequences of multiplicity $k$}~\cite{SA98,MNS14,FM09},
which for $k=2$ are the classical Skolem sequences~\cite{Sko57}. For
$\delta=2$ they are the \emph{Langford sequences}, usually denoted $L(k,n)$:
there are exactly $j$ other symbols between consecutive copies of $j$ in the
usual description with symbols $1,\dots,n$~\cite{Lan58,Dav59,Lev68}.

For $k=2$ the existence question is completely solved: Skolem sequences exist
if and only if $n\equiv 0,1\pmod 4$~\cite{Sko57}, Langford sequences if and only
if $n\equiv 0,3\pmod 4$~\cite{Dav59}, and generalized Langford sequences of
every defect were characterized by Simpson~\cite{Sim83}. For multiplicity
$3$, Levine~\cite{Lev68} proved that $L(3,n)$ can exist only if
$n\equiv 0,1,8\pmod 9$ and conjectured that for $n>8$ this condition is also
sufficient. Solutions are known for $n=9,10,17,18,19$ and a number of
further values~\cite{Mil,OEIS}, but to our knowledge the conjecture is
still open. For multiplicity
$4$ the necessary condition is $n\equiv 0,7\pmod 8$, and Miller~\cite{Mil}
lists three solutions of $L(4,24)$ (up to reversal). Skolem-type sequences of multiplicity
$3$ and $4$ are known only for a few small orders~\cite{MNS14,Che24,OEIS}.
Theorem~\ref{thm:main} settles all these questions for large orders.

\begin{corollary}\label{cor:langford}
Let $k\ge2$ and let $\varepsilon_k$ be as in Theorem~\ref{thm:main}. For all
sufficiently large $n$ and all $1\le\delta\le\varepsilon_k n$, a generalized
Langford sequence of multiplicity $k$, defect $\delta$ and order $n$ exists if
and only if
\[
  p \ \Big|\ \Big\lfloor\frac{\delta+n-1}{p^j}\Big\rfloor-
  \Big\lfloor\frac{\delta-1}{p^j}\Big\rfloor\qquad
  \text{for every prime power $p^j\mid k$, $j\ge1$.}
\]
In particular, for all sufficiently large $n$:
\begin{enumerate}[(a)]
\item a Skolem-type sequence of multiplicity $k$ and order $n$ exists if and
only if $n\bmod p^{a+1}<p$ for every prime power $p^a\,\|\,k$;
\item a Langford sequence $L(k,n)$ exists if and only if
$(n+1)\bmod p^{a+1}<p$ for every prime power $p^a\,\|\,k$.
\end{enumerate}
\end{corollary}

For $k=3$ part (b) gives $n\equiv 0,1,8\pmod 9$, so Levine's conjecture
holds for all sufficiently large $n$. For $k=4$ it gives $n\equiv 0,7\pmod 8$,
for $k=5$ it gives $n\equiv 0,1,2,3,24\pmod{25}$, and for $k=6$ it gives
$n\equiv 0,8,19,27,28,35\pmod{36}$. For Skolem-type sequences of
multiplicity $3$, part (a) gives $n\equiv 0,1,2\pmod 9$, which proves a
conjecture of Chen~\cite[Conjecture~16]{Che24} for large $n$.

For $k=2$, Theorem~\ref{thm:main} concerns \emph{perfect Skolem sets}: a set
$D$ of $n$ positive integers is a perfect Skolem set if $[2n]$ can be
partitioned into pairs $\{a_d,a_d+d\}$, $d\in D$. Nordh~\cite{Nor08}
observed two necessary conditions: $D$ has an even number of even elements,
and for every $m\le n$ the sum of the $m$ largest elements of $D$ is at most
$m(2n-m)$. He conjectured that these conditions are also sufficient for
every set $D$~\cite[Conjecture~8]{Nor08}, and verified this by computer for
$n\le 20$.

\begin{corollary}\label{cor:nordh}
There is $\varepsilon>0$ such that for all sufficiently large $n$ every
$n$-element set $D\subseteq[(1+\varepsilon)n]$ with an even number of even
elements is a perfect Skolem set. In particular, Nordh's conjecture holds for
all such sets.
\end{corollary}

For $k\ge3$ the picture is different. Nordh's density condition has a
natural analogue for every $k$ (Remark~\ref{rem:density}), but together with
\cond{} it is not sufficient: for every $k\ge3$ there are intervals $D$ of
arbitrarily large size that satisfy both conditions and are not the set of
differences of any perfect rhythmic tiling
(Proposition~\ref{prop:nordhfails}). We also prove the inequality
$\sum_{d\in D}d^2\le n^3$ for $k\ge3$ (Proposition~\ref{prop:squares}),
which for $k=3$ is a further necessary condition.

\subsection{Prescribed differences in the shortest interval}
The original motivation of~\cite{ADGP} was the packing problem with all
differences prescribed. Let $\mu_k(n)$ be the least $m$ such that $[m]$
contains pairwise disjoint progressions $\AP(a_1,1),\AP(a_2,2),\dots,\AP(a_n,n)$.
(In the notation of~\cite{ADGP,MWWY} this is $M_n(k)$, with the roles of the
letters exchanged.) Clearly $\mu_k(n)\ge kn$. Alon, Dębski, Grytczuk and
Przybyło showed that $\mu_k(n)\le 3kn$ for large $n$ and conjectured that
$\mu_k(n)=(1+o(1))kn$~\cite[Conjecture~7]{ADGP}. This was proved by Mao, Wang,
Wei and Yang~\cite{MWWY}, who showed that
$\mu_k(n)\le k\lceil(1+\varepsilon)n\rceil$ for every $\varepsilon>0$ and all
large $n$. In their concluding remarks they ask for an explicit function
$f_k(n)=o(n)$ with $\mu_k(n)\le kn+f_k(n)$, and for the pairs $(k,n)$ with
$\mu_k(n)=kn$. For fixed $k$ and large $n$ we answer both questions: the
exact correction is bounded and periodic. For $k=2$ the exact value is classical:
$\mu_2(n)=2n$ for $n\equiv0,1\pmod4$ and $\mu_2(n)=2n+1$ otherwise, by the
theorems of Skolem~\cite{Sko57} and O'Keefe~\cite{OKe61}.

To state the exact answer for every $k$ we need the residue profiles
introduced in Section~\ref{sec:profiles}: for a finite set $X\subseteq\Z$, the
vector $\pi(X)\in\Z^{\Zk}$ counts the elements of $X$ in each residue class
modulo $k$, and $\Lam\subseteq\Z^{\Zk}$ is the lattice defined
in~\eqref{eq:lattice}. Let $h_k(n)$ be the least integer $h\ge 0$ for which
there is a vector $z\in\Z_{\ge0}^{\Zk}$ with
\begin{equation}\label{eq:hk}
  \sum_{r\in\Zk}z_r=h\qquad\text{and}\qquad
  \pi([kn+h])-z-\sum_{d=1}^{n}u_d\in\Lam ,
\end{equation}
where the vectors $u_d$ are defined in~\eqref{eq:ud}. Thus $h_k(n)$ is
determined by a finite computation in $\Z^{\Zk}$.

\begin{theorem}\label{thm:shortest}
Let $k\ge2$.
\begin{enumerate}[(i)]
\item $\mu_k(n)\ge kn+h_k(n)$ for every $n$, with equality for all
sufficiently large $n$.
\item The function $h_k$ is periodic with least period $k\rad(k)$, and
$0\le h_k(n)\le (k-1)B_k\le (k-1)^2$. Moreover, $h_k(n)=0$ if and only if
$n\bmod p^{a+1}<p$ for every prime power $p^a\,\|\,k$.
\item If $k$ is squarefree, then for every $n$
\[
  h_k(n)=(k-1)\max_{p\mid k}\,\res{-\lfloor n/p\rfloor}{p}.
\]
\item If $k=p^a$ is a prime power, then $h_k(n)=kT-R^*$, where
$T=\sum_{s=1}^{a}\res{-c_{p,s}(n)}{p}$ and $R^*$ is defined in
Section~\ref{sec:shortest}.
\end{enumerate}
\end{theorem}

For example, for all large $n$,
\[
  \mu_3(n)=3n+\begin{cases}0,& \lfloor n/3\rfloor\equiv 0\pmod 3,\\
  4,& \lfloor n/3\rfloor\equiv 1\pmod 3,\\ 2,& \lfloor n/3\rfloor\equiv 2\pmod 3,
  \end{cases}
  \qquad
  \mu_4(n)=4n+\begin{cases}0,& n\equiv 0,1\pmod 8,\\ 3,& n\equiv 2,3,6,7\pmod 8,\\
  5,& n\equiv 4,5\pmod 8,\end{cases}
\]
and for a prime $p$ we get $\mu_p(n)=pn+(p-1)(p-s)$ when
$s=\res{\lfloor n/p\rfloor}{p}\ne0$ and $\mu_p(n)=pn$ when $s=0$. For
$k=2$, parts (i) and (iii) give back, for large $n$, the values of $\mu_2(n)$
that follow from the theorems of Skolem and O'Keefe quoted above.
Lower bounds of this type for the number of empty positions in Skolem-type
sequences of prime multiplicity were found earlier by Shalaby and
Al-Gwaiz~\cite{SA98}; see also~\cite{MNS14}.

\subsection{The method}
The proof of Theorem~\ref{thm:main} uses the absorption method, introduced
by Rödl, Ruciński and Szemerédi~\cite{RRS06}, in the form of the
\emph{distributive absorption} of Montgomery~\cite{Mon14}. It has three
ingredients.

First, we construct explicit \emph{harmonic weights} on the progressions in
$[kN]$ with differences in $[N]$. They come from a flow of value one on the
transitive tournament on $\{0,1,\dots,N\}$ in which the arcs of length $d$
carry total weight $1/d$; each arc of length $d$ corresponds to a block of
$kd$ consecutive integers, which splits into $d$ progressions of
difference $d$. This gives a fractional tiling of $[kN]$ in which every
difference is used with total weight one. A similar harmonic identity, in
a probabilistic form, was used by Mao, Wang, Wei and Yang~\cite{MWWY}.
After local corrections, a theorem of Kahn~\cite{Kah96} turns the fractional
tiling into a tiling of all but $o(N)$ points of any prescribed set $V$ that
contains almost all of $[kN]$, with differences from any prescribed set $E$
that contains almost all of $[N]$, provided that $|V|=k|E|$
(Lemma~\ref{lem:almost}).

Second, the leftover points and differences are absorbed. An absorbing
structure built on a robust bipartite graph of Montgomery~\cite{Mon14}
allows us to tile its own vertex set together with \emph{any} prescribed
half of a reservoir set, as long as the reservoir is used equally in every
residue class modulo $k$.

Third, the residue classes have to be balanced exactly. Here the arithmetic
enters: the residue profile of a progression $\AP(a,d)$ depends only on
$\gcd(d,k)$ and on $a$ modulo $\gcd(d,k)$, and the differences of profiles
with the same value of $\gcd(d,k)$ generate a lattice $\Lam$. A pair $(X,D)$ can be tileable only if a certain vector
$\Phi(X,D)$ lies in $\Lam$. We show that this necessary condition is also
sufficient when almost all points and differences are present
(Theorem~\ref{thm:removed}), and that for $X=[kn]$ it is equivalent to \cond.

\subsection{Organization}
Section~\ref{sec:profiles} introduces residue profiles and proves the
necessity of \cond. Section~\ref{sec:removed} states the main technical
result, Theorem~\ref{thm:removed}, and derives Theorem~\ref{thm:main}.
Section~\ref{sec:almost} constructs almost perfect tilings, and
Section~\ref{sec:absorb} builds the absorbers and proves
Theorem~\ref{thm:removed}. Section~\ref{sec:largest} proves
Theorems~\ref{thm:johnson} and~\ref{thm:largest} and
Corollaries~\ref{cor:langford} and~\ref{cor:nordh}, and discusses further
necessary conditions. Section~\ref{sec:shortest} proves
Theorem~\ref{thm:shortest}. We close with open problems and a remark on
Nordh's conjecture in Section~\ref{sec:problems}.

Throughout the paper $k$ is fixed, and all constants may depend on $k$. We
write $\log$ for the natural logarithm. Floor and ceiling signs are omitted
when they do not matter.

\section{Residue profiles}\label{sec:profiles}

Let $\Zk=\Z/k\Z$, and let $(e_r)_{r\in\Zk}$ be the standard basis of
$\Z^{\Zk}$. We write $\ones=\sum_{r}e_r$ and $\|w\|_1=\sum_r|w_r|$.

\begin{definition}\label{def:profile}
The \emph{profile} of a finite set $X\subseteq\Z$ is the vector
$\pi(X)\in\Z^{\Zk}$ with $\pi(X)_r=|\{x\in X:x\equiv r\pmod k\}|$. For a
divisor $g$ of $k$ and $a\in\Z$ let
\[
  v_{g,a}=g\sum_{r\in\Zk,\ r\equiv a \ (\mathrm{mod}\ g)}e_r ;
\]
this depends only on $g$ and on $a$ modulo $g$, and $v_{1,a}=\ones$. For a
positive integer $d$ put
\begin{equation}\label{eq:ud}
  u_d=v_{\gcd(d,k),0}.
\end{equation}
Let $\Lam$ be the subgroup of $\Z^{\Zk}$ generated by the vectors
\begin{equation}\label{eq:lattice}
  v_{g,a}-v_{g,b}\qquad(g\mid k,\ a,b\in\Z),
\end{equation}
which we call the \emph{generators} of $\Lam$. Finally, for a finite set
$X\subseteq\Z$ and a finite set $D$ of positive integers let
\[
  \Phi(X,D)=\pi(X)-\sum_{d\in D}u_d\ \in\Z^{\Zk}.
\]
\end{definition}

\begin{lemma}\label{lem:profileAP}
For all integers $a$ and $d\ge1$ we have $\pi(\AP(a,d))=v_{\gcd(d,k),a}$.
\end{lemma}

\begin{proof}
Let $g=\gcd(d,k)$. The residues of $a+id$ modulo $k$, for
$i=0,1,\dots,k-1$, run periodically with period $k/g$ through the $k/g$
residues $r\equiv a\pmod g$. Hence each of these residues occurs exactly $g$
times.
\end{proof}

\begin{lemma}\label{lem:necessary}
If $(X,D)$ is tileable, then $\Phi(X,D)\in\Lam$. Moreover, $\Phi$ is additive:
if $X\cap X'=\emptyset$ and $D\cap D'=\emptyset$, then
$\Phi(X\cup X',D\cup D')=\Phi(X,D)+\Phi(X',D')$.
\end{lemma}

\begin{proof}
If $\{\AP(a_d,d):d\in D\}$ is a $D$-tiling of $X$, then by
Lemma~\ref{lem:profileAP}
\[
  \Phi(X,D)=\sum_{d\in D}\bigl(v_{\gcd(d,k),a_d}-v_{\gcd(d,k),0}\bigr)\in\Lam .
\]
Additivity is clear.
\end{proof}

The next lemma translates the condition $\Phi\in\Lam$ for a full interval
into the congruences~\cond.

\begin{lemma}\label{lem:Ck}
Let $D$ be a finite set of positive integers and $n=|D|$. Then
$\Phi([kn],D)\in\Lam$ if and only if $D$ satisfies \cond.
\end{lemma}

\begin{proof}
Note that $\pi([kn])=n\ones$.

\emph{Necessity.} Suppose that $\Phi([kn],D)\in\Lam$. Writing the element
$\Phi([kn],D)$ of $\Lam$ as an integer combination of generators, we get
integers $x_{g,a}$ ($g\mid k$, $a\in\Zk$) with
\begin{equation}\label{eq:repr}
  n\ones=\sum_{g\mid k}\sum_{a\in\Zk}x_{g,a}v_{g,a}
  \quad\text{and}\quad
  \sum_{a\in\Zk}x_{g,a}=|\{d\in D:\gcd(d,k)=g\}|\ \ \text{for every } g\mid k.
\end{equation}
The coefficients $x_{g,a}$ may be negative; we only use that they are
integers. Fix a prime power $p^j\mid k$, $j\ge 1$, and consider the additive
homomorphism $\psi\colon\Z^{\Zk}\to\mathbb Q^{\Z_{p^j}}$ given by
$(\psi w)_c=\frac{p^j}{k}\sum_{r\equiv c\ (\mathrm{mod}\ p^j)}w_r$. Although
$\psi$ need not be integer-valued on the whole of $\Z^{\Zk}$, its values on
the vectors $v_{g,a}$ are integral, as we now show. For
$g\mid k$ let $h=\gcd(g,p^j)$. The system $r\equiv a\pmod g$,
$r\equiv c\pmod{p^j}$ is solvable if and only if $a\equiv c\pmod h$, and
then it has exactly $k/\lcm(g,p^j)=kh/(gp^j)$ solutions $r\in\Zk$. Hence
\[
  \psi(v_{g,a})=h\sum_{c\in\Z_{p^j},\ c\equiv a\ (\mathrm{mod}\ h)}e_c ,
  \qquad \psi(\ones)=\ones .
\]
If $p^j\nmid g$, then $h\mid p^{j-1}$, and $\psi(v_{g,a})$ is invariant
under the shift $c\mapsto c+p^{j-1}$ of $\Z_{p^j}$; so is $n\ones$. Applying
$\psi$ to~\eqref{eq:repr} we conclude that the vector
$\sum_{g:\,p^j\mid g}\sum_{a}x_{g,a}\,p^j e_{a\bmod p^j}$ is invariant
under this shift. Thus the integers
$Y_c=\sum_{g:\,p^j\mid g}\sum_{a\equiv c\ (\mathrm{mod}\ p^j)}x_{g,a}$
($c\in\Z_{p^j}$) satisfy $Y_c=Y_{c+p^{j-1}}$, and consequently
$\sum_{c\in\Z_{p^j}}Y_c$ is divisible by $p$. By~\eqref{eq:repr} this sum
equals $|\{d\in D:p^j\mid\gcd(d,k)\}|=N_{p^j}(D)$.

\emph{Sufficiency.} Let $G=\Z^{\Zk}/\Lam$. All vectors $v_{g,a}$ with a
fixed $g$ have the same image in $G$, which we denote by $w_g$. We claim the
following.
\begin{enumerate}[(a)]
\item If $gp\mid k$ with $p$ prime, then $p(w_{gp}-w_g)=0$. Indeed,
$\sum_{i=0}^{p-1}v_{gp,a+ig}=p\,v_{g,a}$.
\item If $p\ne q$ are primes with $gpq\mid k$, then
$w_{gpq}-w_{gp}-w_{gq}+w_g=0$. Indeed, by (a) this element is annihilated
by $p$ (write it as $(w_{gqp}-w_{gq})-(w_{gp}-w_g)$) and by $q$ (write it as
$(w_{gpq}-w_{gp})-(w_{gq}-w_g)$).
\item If $gp\mid k$ and $e=\nu_p(g)$, then
$w_{gp}-w_g=w_{p^{e+1}}-w_{p^e}$. Indeed, if $q$ is a prime divisor of
$g/p^e$, then $q\ne p$, and (b) applied to $g/q$ gives
$w_{gp}-w_g=w_{(g/q)p}-w_{g/q}$. Iterating this identity (the primes $q$
may repeat) we arrive at $g=p^e$.
\item For every $g\mid k$,
$w_g-w_1=\sum_{p^j\mid g,\ j\ge 1}(w_{p^j}-w_{p^{j-1}})$, where the sum is
over prime powers. This follows from (c) by induction on the number of prime
factors of $g$, counted with multiplicity.
\end{enumerate}
Since $p^j\mid\gcd(d,k)$ if and only if $p^j\mid d$ (for $p^j\mid k$), by (d)
the image of $\Phi([kn],D)=n\,v_{1,0}-\sum_{d\in D}u_d$ in $G$ is
\[
  n w_1-\sum_{d\in D}w_{\gcd(d,k)}
  =-\sum_{p^j\mid k,\ j\ge1}N_{p^j}(D)\,\bigl(w_{p^j}-w_{p^{j-1}}\bigr).
\]
By (a) applied with $g=p^{j-1}$ and by \cond{}, every term of the last sum
vanishes. Hence $\Phi([kn],D)\in\Lam$.
\end{proof}

Lemmas~\ref{lem:necessary} and~\ref{lem:Ck} prove the necessity part of
Theorem~\ref{thm:main}. We also record two simple facts about $\Lam$.

\begin{lemma}\label{lem:latticefacts}
\leavevmode\phantomsection
\begin{enumerate}[(a)]
\item Every element of $\Lam$ has coordinate sum $0$, and every vector with
coordinate sum $0$ whose coordinates are all divisible by $k$ lies in $\Lam$.
In particular, a vector $w\in\Z^{\Zk}$ lies in $\Lam$ if and only if its
coordinate sum is $0$ and its reduction modulo $k$ lies in the image of
$\Lam$ in $(\Z/k\Z)^{\Zk}$. (The coordinate sum has to be checked
separately: $0$ and $ke_0$ have the same reduction, but $ke_0\notin\Lam$.)
\item There is a constant $C_1=C_1(k)\ge1$ such that every $w\in\Lam$ is a
sum of at most $C_1(1+\|w\|_1)$ generators~\eqref{eq:lattice}.
\end{enumerate}
\end{lemma}

\begin{proof}
(a) Every generator has coordinate sum $0$, and
$v_{k,a}-v_{k,0}=k(e_a-e_0)$. The vectors $k(e_a-e_0)$, $a\in\Zk$, generate
all zero-sum vectors with coordinates in $k\Z$. For the last statement, if
$w$ has coordinate sum $0$ and $w\equiv\lambda\pmod k$ for some
$\lambda\in\Lam$, then $w-\lambda$ has coordinate sum $0$ and all its
coordinates are divisible by $k$, so $w\in\Lam$.

(b) The negative of a generator is a generator. Given $w\in\Lam$, subtract
or add the generators $k(e_a-e_0)$, $a\ne 0$, until every coordinate $w_a$
with $a\ne0$ lies in $[0,k-1]$; this takes at most $\|w\|_1/k+k$ steps. The
resulting vector lies in $\Lam$, so its coordinate sum is zero, and
therefore it belongs to a finite set of vectors depending only on $k$. Fix a
representation of each of them as a sum of generators.
\end{proof}

\section{The main technical theorem}\label{sec:removed}

Theorem~\ref{thm:main} follows from the following statement, in which a
small fraction of the points and of the differences may be missing.

\begin{theorem}\label{thm:removed}
For every $k\ge2$ there are $\delta>0$ and $N_0$ with the following property.
Let $N\ge N_0$, and let $X\subseteq[kN]$ and $D\subseteq[N]$ satisfy
$|X|=k|D|$ and $|D|\ge(1-\delta)N$. Then $(X,D)$ is tileable if and only if
$\Phi(X,D)\in\Lam$.
\end{theorem}

\begin{proof}[Proof of Theorem~\ref{thm:main}, assuming
Theorem~\ref{thm:removed}]
Necessity was proved in Section~\ref{sec:profiles}. Let $\delta,N_0$ be as in
Theorem~\ref{thm:removed} and put $\varepsilon=\delta/2$. Let $D$ be an
$n$-element subset of $[(1+\varepsilon)n]$ satisfying \cond, and let
$N=\lfloor(1+\varepsilon)n\rfloor\ge n$. Then $D\subseteq[N]$,
$[kn]\subseteq[kN]$ and $|D|=n\ge N/(1+\varepsilon)\ge(1-\delta)N$. If
$N\ge N_0$, then Lemma~\ref{lem:Ck} and Theorem~\ref{thm:removed} show that
$[kn]$ has a $D$-tiling.
\end{proof}

The proof of Theorem~\ref{thm:removed} occupies the next two sections. Its
necessity part is Lemma~\ref{lem:necessary}. For sufficiency, we first set
aside an absorbing structure (Section~\ref{sec:absorb}), then tile almost
all of the remaining points (Section~\ref{sec:almost}), and finally use the
absorbing structure to finish.

\section{Almost perfect tilings}\label{sec:almost}

In this section we prove the following lemma. No arithmetic conditions are
needed here.

\begin{lemma}\label{lem:almost}
For every $k\ge 2$ there is $\xi>0$ such that for every $\gamma>0$ there is
$N_1$ with the following property. Let $N\ge N_1$, and let $V\subseteq[kN]$
and $E\subseteq[N]$ satisfy $|V|=k|E|$ and $|E|\ge(1-\xi)N$. Then there are
pairwise disjoint progressions contained in $V$, with pairwise distinct
differences belonging to $E$, that cover all but at most $\gamma N$ points
of $V$.
\end{lemma}

We find a fractional version first and then apply a theorem of Kahn. It is
convenient to call the differences \emph{colours}. A \emph{weighting} is a
function $w$ from a set of progressions to $\R$; the \emph{load} of a point
$x$ is $\sum_{A\ni x}w(A)$, and the \emph{load} of a colour $d$ is the sum of
$w(A)$ over the progressions $A$ of difference $d$.

\subsection{Harmonic weights}
Let $N\ge 2$ and let $H_s=\sum_{i=1}^s 1/i$ ($H_0=0$). For integers
$0\le t<t+d\le N$ define
\begin{equation}\label{eq:f}
  f(t,d)=\frac1N\cdot
  \begin{cases}
   1, & t=0,\\[1pt]
   \dfrac1d-\dfrac1{t+d}, & 0<t<N-d,\\[6pt]
   H_{N-1}-H_{d-1}, & t=N-d>0,
  \end{cases}
\end{equation}
and $\bar f(t,d)=\frac12\bigl(f(t,d)+f(N-d-t,d)\bigr)$. We think of $(t,d)$ as
the arc $t\to t+d$ of the transitive tournament on $\{0,1,\dots,N\}$.

\begin{lemma}\label{lem:flow}
The function $\bar f$ is nonnegative and
\begin{enumerate}[(i)]
\item for every $s\in[N]$, $\sum \bar f(t,d)=1$, where the sum is over all arcs
with $t<s\le t+d$;
\item for every $d\in[N]$, $\sum_{t=0}^{N-d}\bar f(t,d)=1/d$.
\end{enumerate}
\end{lemma}

\begin{proof}
Nonnegativity is clear. We first show that $f$ is a flow of value $1$ from
$0$ to $N$. The total weight of the arcs leaving $0$ is
$\sum_{d=1}^N 1/N=1$. Let $0<t<N$. The arcs entering $t$ are $(0,t)$ and
$(t-d,d)$ with $1\le d<t$, the latter being interior arcs; so
\[
  N\cdot(\text{inflow at } t)=1+\sum_{d=1}^{t-1}\Bigl(\frac1d-\frac1t\Bigr)=H_t .
\]
The arcs leaving $t$ are $(t,d)$ with $d<N-t$, which are interior, and
$(t,N-t)$, which ends at $N$; so
\begin{align*}
  N\cdot(\text{outflow at } t)&=\sum_{d=1}^{N-t-1}\Bigl(\frac1d-\frac1{t+d}\Bigr)
  +H_{N-1}-H_{N-t-1}\\
  &=H_{N-t-1}-(H_{N-1}-H_t)+H_{N-1}-H_{N-t-1}=H_t .
\end{align*}
Thus $f$ is a flow of value $1$. The map $(t,d)\mapsto(N-d-t,d)$ reverses
the tournament, so $f(N-d-t,d)$ is also a flow of value one from $0$ to $N$,
and so is $\bar f$. Property (i) is the statement that the flow through every cut
$\{0,\dots,s-1\}\,|\,\{s,\dots,N\}$ equals the value of the flow. For (ii)
with $d<N$,
\[
  N\sum_{t=0}^{N-d}f(t,d)=1+\Bigl(\frac{N-d-1}{d}-(H_{N-1}-H_d)\Bigr)
  +(H_{N-1}-H_{d-1})=1+\frac{N-d}{d}=\frac Nd ,
\]
and for $d=N$ the sum is $f(0,N)=1/N$. The reflection does not change these
sums.
\end{proof}

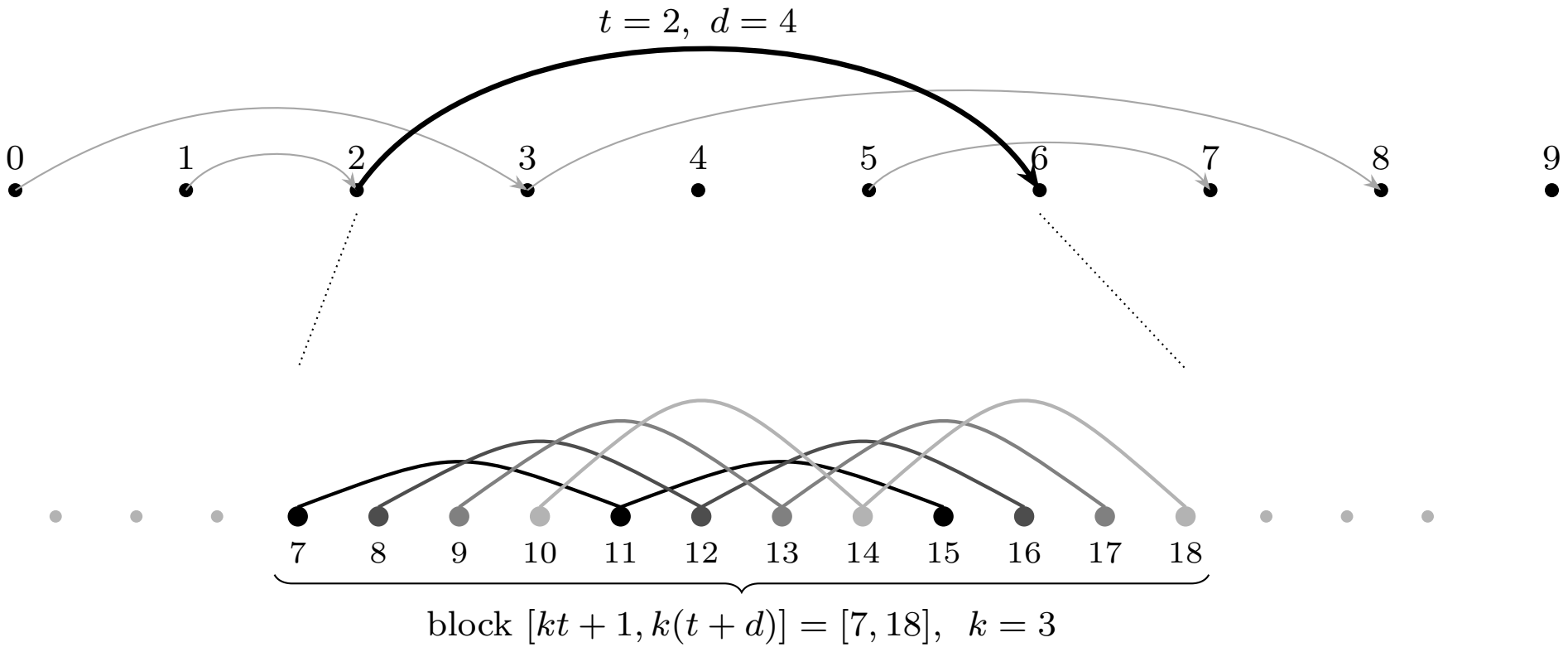
\begin{figure}[ht]
\centering
\begin{tikzpicture}[x=0.62cm,y=0.62cm]
  \foreach \t in {0,...,9} {\fill (\t*2.2,4.2) circle (1.6pt);
     \node[above,font=\scriptsize] at (\t*2.2,4.25) {$\t$};}
  \draw[black!35,->,>={Stealth[length=4pt]}] (0,4.2) .. controls (2.2,5.6) and (4.4,5.6) .. (6.6,4.2);
  \draw[black!35,->,>={Stealth[length=4pt]}] (6.6,4.2) .. controls (8.8,5.9) and (15.4,5.9) .. (17.6,4.2);
  \draw[black!35,->,>={Stealth[length=4pt]}] (2.2,4.2) .. controls (2.6,4.8) and (4.0,4.8) .. (4.4,4.2);
  \draw[black!35,->,>={Stealth[length=4pt]}] (11,4.2) .. controls (11.6,5.0) and (14.8,5.0) .. (15.4,4.2);
  \draw[very thick,->,>={Stealth[length=6pt]}] (4.4,4.2) .. controls (6,6.6) and (11.6,6.6) .. (13.2,4.2);
  \node[font=\scriptsize] at (8.8,6.35) {$t=2,\ d=4$};
  \foreach \x in {4,...,21} {\fill[black!30] ({(\x-3.5)*1.04},0) circle (1.4pt);}
  \foreach \x in {7,...,18} {\node[below,font=\tiny] at ({(\x-3.5)*1.04},-0.12) {$\x$};}
  \draw[decorate,decoration={brace,amplitude=4pt,mirror}] ({(7-3.5)*1.04-0.3},-0.75) -- ({(18-3.5)*1.04+0.3},-0.75)
      node[midway,below=4pt,font=\scriptsize] {block $[kt+1,k(t+d)]=[7,18]$, \ $k=3$};
  \foreach \i/\c in {0/black,1/black!70,2/black!50,3/black!30} {
     \pgfmathsetmacro{\a}{7+\i}
     \foreach \j in {0,1,2} {\fill[\c] ({(\a+4*\j-3.5)*1.04},0) circle (2.3pt);}
     \draw[\c,thick] ({(\a-3.5)*1.04},0.12) .. controls ({(\a+2-3.5)*1.04},{0.9+0.35*\i}) .. ({(\a+4-3.5)*1.04},0.12);
     \draw[\c,thick] ({(\a+4-3.5)*1.04},0.12) .. controls ({(\a+6-3.5)*1.04},{0.9+0.35*\i}) .. ({(\a+8-3.5)*1.04},0.12);
  }
  \draw[densely dotted] (4.4,3.9) -- ({(7-3.5)*1.04},1.9);
  \draw[densely dotted] (13.2,3.9) -- ({(18-3.5)*1.04},1.9);
\end{tikzpicture}
\caption{Harmonic weights for $k=3$ and $N=9$. An arc $t\to t+d$ of the
tournament on $\{0,\dots,N\}$ (thick) corresponds to the block of $kd$
consecutive integers $[kt+1,k(t+d)]$, which splits into the $d$ progressions
$\AP(kt+i,d)$, $1\le i\le d$; here $\{7,11,15\}$, $\{8,12,16\}$,
$\{9,13,17\}$ and $\{10,14,18\}$. Each of them receives the weight
$\bar f(t,d)$ of the arc.}
\label{fig:flow}
\end{figure}

With an arc $(t,d)$ we associate the block $[kt+1,k(t+d)]$ of $kd$
consecutive integers. It is the disjoint union of the $d$ progressions
\[
  \AP(kt+i,d),\qquad i=1,2,\dots,d
\]
(see Figure~\ref{fig:flow}). A progression $\AP(a,d)$ is one of them if and
only if $1\le a-kt\le d$. For a progression $\AP=\AP(a,d)\subseteq[kN]$ with
$d\le N$ define
\[
  w_0(\AP)=\sum_{\substack{t\in\Z,\ 0\le t\le N-d\\ 1\le a-kt\le d}}\bar f(t,d).
\]
The condition $0\le t\le N-d$ restricts the sum to existing arcs.

\begin{lemma}\label{lem:w0}
Let $N\ge 20(k+1)$ and $c_0=1/(160k^2)$.
\begin{enumerate}[(i)]
\item Every point of $[kN]$ has load $1$ and every colour $d\in[N]$ has
load $1$ in $w_0$.
\item $w_0(\AP(a,d))\le(3+\log(N/d))/N$ for every progression
$\AP(a,d)\subseteq[kN]$ with $d\le N$.
\item $w_0(\AP(a,d))\ge c_0/N$ for every progression $\AP(a,d)\subseteq[kN]$
with $N/10\le d\le N$.
\end{enumerate}
\end{lemma}

\begin{proof}
(i) A point $x$ lies in the block of the arc $(t,d)$ if and only if
$t<\lceil x/k\rceil\le t+d$, and then it lies in exactly one of the $d$
progressions of that block. Hence the load of $x$ is the flow through the
cut at $s=\lceil x/k\rceil$, which is $1$ by Lemma~\ref{lem:flow}(i). The
load of the colour $d$ is $d\sum_t\bar f(t,d)=1$ by Lemma~\ref{lem:flow}(ii).

(ii) The arcs contributing to $w_0(\AP(a,d))$ have $kt\in[a-d,a-1]$, so
there are at most $d$ of them. For an interior arc ($0<t<N-d$) the arc
$(N-d-t,d)$ is also interior, so $\bar f(t,d)\le 1/(Nd)$, and the interior arcs
contribute at most $1/N$ in total. If $d<N$, the two boundary arcs $t=0$ and
$t=N-d$ have
$\bar f(0,d)=\bar f(N-d,d)=\frac{1}{2N}(1+H_{N-1}-H_{d-1})\le\frac1{2N}(2+\log(N/d))$,
because $H_{N-1}-H_{d-1}\le 1/d+\log((N-1)/d)$. For $d=N$ we have
$w_0=\bar f(0,N)=1/N$.

(iii) If one of the boundary arcs contributes, then
$w_0(\AP(a,d))\ge \bar f(0,d)\ge 1/(2N)$. Otherwise $a>d$ (the arc $t=0$ does not
contribute) and $a\le k(N-d)$ (the arc $t=N-d$ does not contribute, and
$a-k(N-d)\le d$ always holds since $a+(k-1)d\le kN$). Then every integer
$t\in[(a-d)/k,(a-1)/k]$ satisfies $0<t<N-d$, and there are at least
$\lfloor(d-1)/k\rfloor\ge d/(2k)$ such integers, as $d\ge N/10\ge 2k+2$.
For each of them
\[
  \bar f(t,d)\ge\frac12 f(t,d)=\frac{t}{2Nd(t+d)}\ge\frac{t}{2N^2d}.
\]
The sum of at least $d/(2k)$ distinct positive integers $t$ is at least
$d^2/(8k^2)$, so $w_0(\AP(a,d))\ge d/(16k^2N^2)\ge c_0/N$.
\end{proof}

\subsection{Correcting the weights}
Fix $V$ and $E$ as in Lemma~\ref{lem:almost}, where $\xi>0$ is a small
constant to be chosen. Let $\mathcal A$ be the set of progressions contained
in $V$ whose differences belong to $E$. We have
$|[kN]\setminus V|\le k\xi N$ and $|[N]\setminus E|\le\xi N$. We modify $w_0$
in four steps into a weighting $w\colon\mathcal A\to[0,\infty)$ in which
every point of $V$ and every colour of $E$ has load exactly $1$. Let
$\tau\in(0,1/10)$ be a constant to be chosen, and put
\[
  C_\tau=3+\log(1/\tau),\qquad \eta=k\tau\bigl(5+\log(1/\tau)\bigr),\qquad
  \rho=\eta+4k^3C_\tau\xi .
\]

\emph{Step 1: flattening the small colours.} For $d<\tau N$, replace the
weights of all progressions of difference $d$ in $[kN]$ by the common value
$1/(kN-(k-1)d)$, the reciprocal of their number. Call the result $w_1$. All
colour loads are still $1$. A point lies in at most $k$ progressions of a
given difference, and $1/(kN-(k-1)d)\le 1/N$. Hence, by
Lemma~\ref{lem:w0}(ii), every point load changes by at most
\[
  \frac kN\sum_{1\le d<\tau N}\Bigl(4+\log\frac Nd\Bigr)
  \le \frac kN\Bigl(4\tau N+\int_0^{\tau N}\log\frac Nx\,dx\Bigr)=\eta .
\]
Moreover $w_1\le C_\tau/N$ everywhere.

\emph{Step 2: restriction and normalization.} Restrict $w_1$ to $\mathcal A$.
That is, we discard every progression that contains a point of
$[kN]\setminus V$ or whose difference lies in $[N]\setminus E$; we call such
points and colours \emph{missing}. There are at most $k\xi N$ missing
points and at most $\xi N$ missing colours. Each discarded progression had
weight at most $C_\tau/N$ in $w_1$, so it suffices to count the discarded
progressions that contribute to a given load.

Consider a colour $d\in E$. Its load in $w_1$ is $1$. It decreases only by
the weights of the discarded progressions of difference $d$, that is, of
those containing a missing point. A point lies in at most $k$ progressions
of difference $d$ (one for each position), so at most $k\cdot k\xi N$
progressions of difference $d$ are discarded, and the load of $d$ decreases
by at most $k^2\xi N\cdot C_\tau/N=k^2C_\tau\xi$.

Consider a point $x\in V$. A discarded progression through $x$ contains a
missing point $y$ or has a missing colour. For a given $y$ there are at most
$\binom k2$ progressions containing both $x$ and $y$, since the positions of
$x$ and $y$ determine the progression. For a given missing colour there are
at most $k$ progressions of that difference through $x$. So the load of $x$
decreases by at most
$(\binom k2k\xi N+k\xi N)C_\tau/N\le k^3C_\tau\xi$.

Now divide the weights of
each colour $d\in E$ by its current load. Assuming $\eta\le1$ and $k^2C_\tau\xi\le 1/2$,
this multiplies every weight by a factor in $[1,1+2k^2C_\tau\xi]$. Call the
result $w_2$. Then every colour of $E$ has load $1$, $w_2\le 2C_\tau/N$, and
the load of every point $x\in V$ lies between $1-\eta-k^3C_\tau\xi$ and
$(1+\eta)(1+2k^2C_\tau\xi)\le 1+\eta+4k^2C_\tau\xi$. So it equals $1-b_x$ with
$|b_x|\le\rho$, and
\[
  \sum_{x\in V}b_x=|V|-k\sum_{\AP\in\mathcal A}w_2(\AP)=|V|-k|E|=0.
\]
Finally, if $\AP\in\mathcal A$ has difference at least $N/10>\tau N$, then
$w_2(\AP)\ge w_0(\AP)\ge c_0/N$ by Lemma~\ref{lem:w0}(iii).

\emph{Step 3: balancing the residue classes.} For $r\in\Zk$ let
$V_r=\{x\in V:x\equiv r\pmod k\}$ and $b^*_r=\sum_{x\in V_r}b_x$, so
$|b^*_r|\le\rho N$ and $\sum_r b^*_r=0$. Let
$J=\{d\in E: k\mid d,\ N/8\le d\le N/4\}$. Then $|J|\ge N/(8k)-1-\xi N\ge
N/(16k)$ if $\xi\le 1/(32k)$ and $N$ is large. For $d\in J$ every progression
of difference $d$ lies in a single residue class; let $\mathcal A_{d,r}$ be
the set of those in $\mathcal A$ that lie in $V_r$. The class $r$ contains at
least $\lfloor (kN-(k-1)d)/k\rfloor\ge 3N/4-1$ first terms of progressions of
difference $d$ in $[kN]$, and every missing point excludes at most $k$ of
them, so $|\mathcal A_{d,r}|\ge 3N/4-1-k^2\xi N\ge N/2$ if $\xi\le1/(8k^2)$
and $N$ is large. Now add
\[
  \frac{b^*_r}{k|J|\,|\mathcal A_{d,r}|}
\]
to the weight of every progression in $\mathcal A_{d,r}$, for all $d\in J$
and $r\in\Zk$, and call the result $w_3$. The load of a colour $d\in J$
changes by $\sum_r b^*_r/(k|J|)=0$. The total load of the points of $V_r$
increases by $\sum_{d\in J}k\cdot b^*_r/(k|J|)=b^*_r$. Each weight changes by
at most
\[
  \frac{\rho N}{k|J|\cdot N/2}=\frac{2\rho}{k|J|}\le\frac{32\rho}{N},
\]
and a point lies in at most $k|J|$ of the modified progressions, so by the
middle bound its load changes by at most $2\rho$. Hence in
$w_3$ every point $x\in V$ has load $1-s_x$ with
\[
  |s_x|\le 3\rho\qquad\text{and}\qquad \sum_{x\in V_r}s_x=0\quad\text{for every } r\in\Zk .
\]

\emph{Step 4: transfers inside the residue classes.} For distinct $u,v$ in the
same residue class modulo $k$, put $h=(v-u)/k\in\Z\setminus\{0\}$ and consider
the $k+1$ numbers $u,u+h,\dots,u+kh=v$. Its first $k$ and its last $k$
terms form two progressions $\AP^-(u,v)$ and $\AP^+(u,v)$ of the same
difference $|h|$. Subtracting $\lambda$ from the weight of $\AP^-(u,v)$ and
adding $\lambda$ to the weight of $\AP^+(u,v)$ moves load $\lambda$ from $u$
to $v$ and changes no other load; we call this a \emph{transfer} from $u$ to
$v$. It is \emph{admissible} if $\AP^\pm(u,v)\in\mathcal A$.

For distinct $x,y\in V_r$, call $z\in V_r$ a \emph{good intermediate} if the
transfers from $x$ to $z$ and from $z$ to $y$ are admissible and
$|z-x|,|z-y|\ge kN/10$, so that both differences are at least $N/10$. We
claim that there are at least $N/2$ good intermediates. Indeed, the class $r$
contains $N$ points of $[kN]$. The condition on distances excludes fewer
than $2N/5+2$ of them. Every point of the two lists other than $x$ and $y$ is
an affine function of $z$ with a nonzero coefficient, so each missing point
excludes at most $2k$ values of $z$. Every missing colour excludes at most
four values of $z$. In total at most $2N/5+2+(2k^2+4)\xi N\le N/2$ values
are excluded if $\xi\le 1/(20(2k^2+4))$ and $N$ is large.

For every ordered pair $(x,y)$ of distinct points of $V_r$ we now route the
amount $s_y/|V_r|$ from $x$ to $y$, splitting it equally among the good
intermediates $z$; for each $z$ this consists of a transfer from $x$ to $z$
and one from $z$ to $y$ of the same amount. The intermediates are not
affected, and the total change of the load of $y$ is
\[
  \sum_{x\ne y}\frac{s_y}{|V_r|}-\sum_{y'\ne y}\frac{s_{y'}}{|V_r|}
  =\frac{(|V_r|-1)s_y+s_y}{|V_r|}=s_y ,
\]
because $\sum_{y'\in V_r}s_{y'}=0$. Call the result $w$. Then every point
of $V$ and every colour of $E$ has load exactly $1$.

It remains to check that $w\ge 0$. Since $|V_r|\ge N-k\xi N\ge N/2$, each
single transfer has amount at most $3\rho/(|V_r|\cdot N/2)\le 12\rho/N^2$
in absolute value. A
given progression is $\AP^-(u,v)$ or $\AP^+(u,v)$ for at most four pairs
$(u,v)$, and each such pair occurs as the first or the second leg of at most
$2N$ routes. Hence Step~4 changes every weight by at most $96\rho/N$, and
Steps~3 and~4 together by at most $128\rho/N$. Only progressions of
difference at least $N/10$ are changed in these steps, and their weights in
$w_2$ are at least $c_0/N$. So $w\ge0$ provided $\rho\le c_0/256$, and then
$w\le 3C_\tau/N$.

We choose the constants as follows: first $\tau$ so small that
$\eta\le c_0/512$, and then $\xi>0$ so small that $4k^3C_\tau\xi\le c_0/512$,
$k^2C_\tau\xi\le 1/2$, and the other conditions on $\xi$ above hold. Then
$\rho\le c_0/256$, and $\xi$ depends only on $k$.

\subsection{From fractional to integral}
We use the following theorem of Kahn~\cite[Theorem~1.2(a)]{Kah96}, in the
formulation of~\cite[Theorem~4.2]{KM26}. A \emph{fractional
matching} of a hypergraph $\mathcal H$ is a function
$\omega\colon E(\mathcal H)\to[0,\infty)$ such that
$\sum_{e\ni u}\omega(e)\le 1$ for every vertex $u$.

\begin{theorem}[Kahn~\cite{Kah96}]\label{thm:kahn}
For every $r\ge 2$ and $\gamma'>0$ there is $\beta>0$ such that the following
holds. If $\mathcal H$ is a hypergraph whose edges have at most $r$ vertices,
and $\omega$ is a fractional matching of $\mathcal H$ with
$\sum_{e\supseteq\{u,v\}}\omega(e)<\beta$ for all distinct vertices $u,v$,
then $\mathcal H$ has a matching with at least
$(1-\gamma')\sum_e\omega(e)$ edges.
\end{theorem}

\begin{proof}[Proof of Lemma~\ref{lem:almost}]
Let $\mathcal H$ be the $(k+1)$-uniform hypergraph with vertex set
$V\sqcup E$ whose edges are the sets $\AP\cup\{d\}$, where
$\AP\in\mathcal A$ has difference $d$. The weighting $w$ constructed above is
a fractional matching of $\mathcal H$ in which every vertex has load $1$, so
$\sum_e w(e)=|E|$. Two distinct points lie together in at most $\binom k2$
edges (their positions determine the progression), a point and a colour lie
together in at most $k$ edges, and two colours lie in no common edge. Hence
all pair loads are at most $3k^2C_\tau/N$, which is smaller than any fixed
$\beta>0$ when $N$ is large. By Theorem~\ref{thm:kahn} with $\gamma'=\gamma/k$, there is a
matching with at least $(1-\gamma/k)|E|$ edges. Its edges are disjoint
progressions in $V$ with distinct colours from $E$, and they leave at most
$k\cdot(\gamma/k)|E|\le\gamma N$ points of $V$ uncovered.
\end{proof}

\section{Absorbers and the proof of Theorem~\ref{thm:removed}}\label{sec:absorb}

\subsection{Switches}
The basic gadget allows us to exchange one point for another in the same
residue class.

\begin{definition}\label{def:switch}
Let $x\ne y$ be integers with $x\equiv y\pmod k$. An \emph{$(x,y)$-switch}
is a triple $(W;d_1,d_2)$, where $W$ is a set of $2k-1$ integers not
containing $x$ and $y$, and $d_1\ne d_2$ are positive integers, such that
both $W\cup\{x\}$ and $W\cup\{y\}$ have $\{d_1,d_2\}$-tilings. We call $W$
the \emph{inner set} and $d_1,d_2$ the \emph{colours} of the switch.
\end{definition}

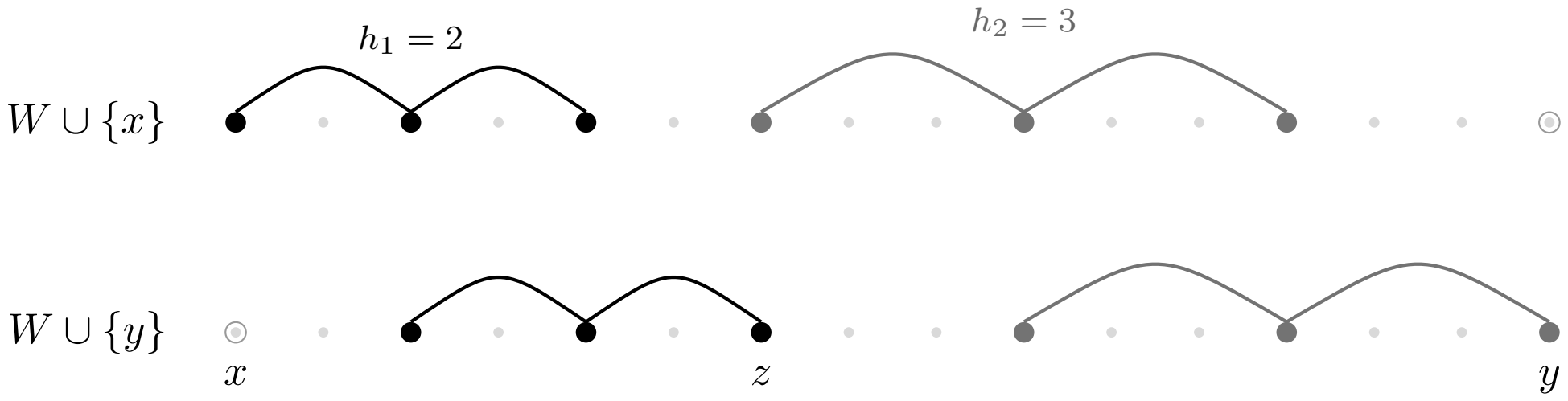
\begin{figure}[ht]
\centering
\begin{tikzpicture}[x=0.72cm,y=0.72cm]
 \foreach \row/\yy in {0/2.4,1/0} {
   \foreach \p in {0,...,15} {\fill[black!15] (\p,\yy) circle (1.2pt);}
 }
 \foreach \p in {0,2,4} {\fill (\p,2.4) circle (2.4pt);}
 \foreach \p in {6,9,12} {\fill[black!55] (\p,2.4) circle (2.4pt);}
 \draw[thick] (0,2.52) .. controls (1,3.2) .. (2,2.52) .. controls (3,3.2) .. (4,2.52);
 \draw[thick,black!55] (6,2.52) .. controls (7.5,3.4) .. (9,2.52) .. controls (10.5,3.4) .. (12,2.52);
 \draw[black!40] (15,2.4) circle (2.4pt);
 \foreach \p in {2,4,6} {\fill (\p,0) circle (2.4pt);}
 \foreach \p in {9,12,15} {\fill[black!55] (\p,0) circle (2.4pt);}
 \draw[thick] (2,0.12) .. controls (3,0.8) .. (4,0.12) .. controls (5,0.8) .. (6,0.12);
 \draw[thick,black!55] (9,0.12) .. controls (10.5,1.0) .. (12,0.12) .. controls (13.5,1.0) .. (15,0.12);
 \draw[black!40] (0,0) circle (2.4pt);
 \foreach \p/\l in {0/x,6/z,15/y} {\node[below,font=\small] at (\p,-0.2) {$\l$};}
 \node[left,font=\small] at (-0.6,2.4) {$W\cup\{x\}$};
 \node[left,font=\small] at (-0.6,0) {$W\cup\{y\}$};
 \node[font=\scriptsize] at (2,3.35) {$h_1=2$};
 \node[font=\scriptsize,black!60] at (9,3.55) {$h_2=3$};
\end{tikzpicture}
\caption{An $(x,y)$-switch for $k=3$ with $x=0$, $z=6$, $y=15$. The inner
set is $W=\{2,4,6,9,12\}$. With the colours $2$ and $3$ one can tile either
$W\cup\{x\}$ (top) or $W\cup\{y\}$ (bottom).}
\label{fig:switch}
\end{figure}

Let $z\equiv x\pmod k$ be a third integer, and put $h_1=(z-x)/k$ and
$h_2=(y-z)/k$. Suppose that $|h_1|\ne|h_2|$ and that the numbers
\begin{equation}\label{eq:switchlists}
  x,\ x+h_1,\ \dots,\ x+kh_1=z,\ z+h_2,\ \dots,\ z+kh_2=y
\end{equation}
are pairwise distinct. Let $W$ consist of these $2k+1$ numbers except $x$
and $y$. Then $(W;|h_1|,|h_2|)$ is an $(x,y)$-switch: $W\cup\{x\}$ is the
union of the first $k$ terms of each of the two progressions
in~\eqref{eq:switchlists}, and $W\cup\{y\}$ is the union of the last $k$
terms of each of them (see Figure~\ref{fig:switch}).

\begin{lemma}\label{lem:switch}
There is $N_2=N_2(k)$ such that the following holds for $N\ge N_2$. Let $x\ne
y$ be points of $[kN]$ with $x\equiv y\pmod k$, let $Y\subseteq[kN]$ and
$C\subseteq[N]$ satisfy $|Y|+|C|\le N/(4k)$. Then there is an $(x,y)$-switch
whose inner set is contained in $[kN]\setminus Y$ and whose two colours lie
in $[N]\setminus C$.
\end{lemma}

\begin{proof}
We use the construction above with $z$ ranging over the $N$ points of $[kN]$
in the residue class of $x$. All numbers in~\eqref{eq:switchlists} lie
between $\min(x,y,z)$ and $\max(x,y,z)$, hence in $[kN]$, and the colours
$|h_1|,|h_2|$ are at most $(kN-1)/k<N$. We exclude $z\in\{x,y\}$ and the
value with $2z=x+y$, which is the only one with $|h_1|=|h_2|$. Write the two
progressions in the direction towards $z$: their terms are
$P_i=((k-i)x+iz)/k$ and $Q_j=((k-j)y+jz)/k$ for $0\le i,j\le k$. For
$i=j<k$ we have $P_i\ne Q_i$, and for $i\ne j$ the equality $P_i=Q_j$ holds
for at most one value of $z$; this excludes at most $(k+1)^2$ values. Every
point of $Y$ equals some $P_i$ or $Q_j$ with $i,j\ge 1$ for at most $2k$
values of $z$, and every colour $c\in C$ equals $|h_1|$ or $|h_2|$ for at most
four values of $z$. Altogether at most
$3+(k+1)^2+2k|Y|+4|C|\le 3+(k+1)^2+N/2<N$ values are excluded.
\end{proof}

\subsection{Parameters}
For the rest of this section fix $X\subseteq[kN]$ and $D\subseteq[N]$ with
$|X|=k|D|$, $|D|\ge(1-\delta)N$ and $\Phi(X,D)\in\Lam$. We call the points
of $[kN]\setminus X$ and the colours of $[N]\setminus D$ \emph{missing}; there
are at most $k\delta N$ missing points and at most $\delta N$ missing colours.
Let $\xi=\xi(k)$ be the constant of Lemma~\ref{lem:almost}, and let
$C_1=C_1(k)\ge1$ be the constant of Lemma~\ref{lem:latticefacts}(b). We fix
positive constants $\lambda$, $\delta$ and $\gamma$, in this order, so that
\begin{equation}\label{eq:params}
  \lambda\le\min\Bigl\{\frac{\xi}{1400k^4},\frac1{5600k^6}\Bigr\},\qquad
  \delta\le\min\Bigl\{\frac\xi2,\frac1{16k^3},\lambda\Bigr\},\qquad
  \gamma\le\min\Bigl\{\frac{\lambda}{16k^2C_1},\frac{c_{\mathrm{res}}}{32k^2C_1}\Bigr\},
\end{equation}
where $c_{\mathrm{res}}=(\lambda/4)^k/(8k^3)$ is the constant of
Lemma~\ref{lem:reservoir} below. In particular
$700k^4\lambda+2k\delta\le 1/(4k^2)$. Finally, $N$ is assumed to be
sufficiently large; the threshold of Lemma~\ref{lem:almost} for our $\gamma$
is chosen last, so there is no circularity. Put
\[
  m=k\lfloor\lambda N/k\rfloor,\qquad M=km,
\]
so that $\lambda N/2\le\lambda N-k\le m\le\lambda N$ and $M\le k\lambda N$.

\subsection{The reservoir}
For $r\in\Zk$ we call $\{x\in\Z:x\equiv r\pmod k\}$ the \emph{class} $r$.

\begin{lemma}\label{lem:reservoir}
Let $c_{\mathrm{res}}=(\lambda/4)^k/(8k^3)$. There are sets $R\subseteq X$ and
$D_0\subseteq D$ such that $R$ has exactly $M$ points and $D_0$ has exactly
$m$ colours in every class, and the following hold.
\begin{enumerate}[label=\textup{(R\arabic*)}]
\item For every $x\in X$ there is a family $\mathcal P_x$ of at least $c_{\mathrm{res}}N$
progressions containing $x$, with pairwise distinct differences that belong
to $D_0$ and are divisible by $k$, whose other $k-1$ terms lie in $R$, and
which are pairwise disjoint apart from $x$.
\item For every $d\in D$ and $a\in\Zk$ there is a family $\mathcal Q_{d,a}$
of at least $c_{\mathrm{res}}N$ pairwise disjoint progressions of difference $d$,
contained in $R$, whose first terms lie in the class $a$.
\end{enumerate}
\end{lemma}

\begin{proof}
First we fix deterministic families. Let $x\in X$, and let $\sigma=1$ if
$x\le kN/2$ and $\sigma=-1$ otherwise. For every $d\le N/2$ with $k\mid d$
the progression $\{x+i\sigma d:0\le i<k\}$ lies in $[kN]$, because
$(k-1)d<kN/2$. There are at least $N/(2k)-1$ such $d$. At most $\delta N$ of
them are missing colours, and every missing point equals $x+i\sigma d$ for
at most $k-1$ values of $d$. So at least $N/(2k)-1-k^2\delta N\ge N/(4k)$ of
these progressions have their difference in $D$ and lie in $X$, provided
$\delta\le 1/(8k^3)$. A point other than $x$ lies in at most $k-1$ of them, so
a greedy choice gives a subfamily $\mathcal P'_x$ of at least $N/(4k^3)$
progressions that are pairwise disjoint apart from $x$. Similarly, for $d\in
D$ and $a\in\Zk$, there are at least $\lfloor N/k\rfloor$ progressions of
difference $d$ in $[kN]$ with first term in the class $a$, since
$kN-(k-1)d\ge N$. Every missing point lies in at most $k$ of them, so at
least $\lfloor N/k\rfloor-k^2\delta N\ge N/(2k)$ of them are contained in $X$.
Each of them meets at most $k^2$ of these progressions (itself included),
since each of its $k$ points lies in at most $k$ progressions of difference
$d$. So a greedy choice gives a family $\mathcal Q'_{d,a}$ of at least
$N/(2k^3)\ge N/(4k^3)$ pairwise disjoint progressions contained in $X$.

Now put every point of $X$ into a random set $R'$ and every colour of $D$
into a random set $D_0'$, all independently with probability $\lambda/4$.
Call a member of $\mathcal P'_x$ \emph{good} if its $k-1$ terms other than
$x$ lie in $R'$ and its difference lies in $D_0'$, and call a member of
$\mathcal Q'_{d,a}$ good if it is contained in $R'$. The members of one
family involve disjoint sets of random choices, so the number of good members
is a binomial random variable with mean at least $(\lambda/4)^kN/(4k^3)$. By
the Chernoff bound, each family has at least $c_{\mathrm{res}}N$ good members with
probability $1-e^{-\Omega(N)}$, and there are at most $2kN$ families.
Moreover, with probability $1-o(1)$ every class contains at most
$\lambda N/2\le M$ points of $R'$ and at most $\lambda N/2\le m$ colours of
$D_0'$. Fix an outcome with all these properties. Every class contains at
least $N-k\delta N\ge M$ points of $X$ and at least $N/k-1-\delta N\ge m$
colours of $D$ (for $\lambda,\delta$ small), so we can enlarge $R'$ and
$D_0'$ within each class to sets $R$ and $D_0$ of the required sizes. Good
members remain good, and the good members form the families $\mathcal P_x$
and $\mathcal Q_{d,a}$.
\end{proof}

Next we fix, for every colour of $D_0$, a \emph{planned} progression. Choose
a map $a\colon D_0\to\Zk$ such that for every pair $(c,b)\in\Zk\times\Zk$
exactly $m/k$ colours $d\in D_0$ satisfy $d\equiv c\pmod k$ and $a(d)=b$.
Then choose pairwise disjoint progressions
\[
  P_d=\AP(s_d,d)\subseteq X\setminus R,\qquad s_d\equiv a(d)\pmod k\qquad(d\in D_0),
\]
one at a time. This is possible: there are at least $\lfloor N/k\rfloor$
progressions of difference $d$ with first term in a given class, and each of
the at most $|R|+k|D_0|+k\delta N\le 2k^2\lambda N+k\delta N$ forbidden points
excludes at most $k$ of them. Let $P=\bigcup_{d\in D_0}P_d$.

\begin{lemma}\label{lem:planned}
The set $P$ has exactly $M$ points in every class.
\end{lemma}

\begin{proof}
Fix $c\in\Zk$ and $0\le i<k$. The $i$-th term $s_d+id$ of $P_d$ lies in the
class $a(d)+ic$. As $d$ ranges over the $m$ colours of $D_0$ in the class $c$,
$a(d)$ takes every value exactly $m/k$ times, and so does $a(d)+ic$. Hence
these colours contribute exactly $k\cdot m/k=m$ points to every class, and
the $k$ choices of $c$ give $km=M$ points in every class.
\end{proof}

Put $F=R\cup P$ and $F_r=\{x\in F:x\equiv r\pmod k\}$, so that $|F_r|=2M$
for every $r\in\Zk$.

\subsection{The absorber}
We use the following robust bipartite graphs of Montgomery~\cite{Mon14}.

\begin{lemma}[{Montgomery~\cite[Lemma~2.8]{Mon14}}]\label{lem:montgomery}
For all sufficiently large $M$ there is a bipartite graph $\Gamma$ with parts
$U$ and $Z\cup F$, where $Z\cap F=\emptyset$, $|U|=3M$ and $|Z|=|F|=2M$, of
maximum degree at most $40$, such that for every $F'\subseteq F$ with
$|F'|=M$ there is a perfect matching between $U$ and $Z\cup F'$.
\end{lemma}

\begin{lemma}\label{lem:absorber}
There are sets $Q\subseteq X\setminus F$ and $D_1\subseteq D\setminus D_0$
with $|Q|+|D_1|\le 700k^4\lambda N$ such that $(Q\cup F',D_1)$ is tileable
for every $F'\subseteq F$ with $|F'\cap F_r|=M$ for all $r\in\Zk$.
\end{lemma}

\begin{figure}[ht]
\centering
\begin{tikzpicture}[x=0.8cm,y=0.8cm]
 \foreach \i in {0,...,5} {\fill (0,{5-\i*0.8}) circle (2pt);}
 \foreach \i in {0,...,7} {\fill ({2.6},{5.3-\i*0.8}) circle (2pt);}
 \draw[rounded corners,black!50] (-0.4,0.6) rectangle (0.4,5.4);
 \draw[rounded corners,black!50] (2.2,2.7) rectangle (3.0,5.6);
 \draw[rounded corners,black!50] (2.2,-0.6) rectangle (3.0,2.5);
 \node[font=\small] at (0,6.0) {$U_r$};
 \node[font=\small,right] at (3.05,4.2) {$Z_r$};
 \node[font=\small,right] at (3.05,1.0) {$F_r$};
 \foreach \a/\b in {0/0,0/3,1/1,1/5,2/2,2/6,3/2,3/4,3/7,4/0,4/5,5/3,5/6,5/7} {
   \draw[black!35] (0,{5-\a*0.8}) -- (2.6,{5.3-\b*0.8});}
 \draw[very thick] (0,{5-2*0.8}) -- (2.6,{5.3-6*0.8});
 \node[left,font=\small] at (-0.4,{5-2*0.8}) {$u$};
 \node[right,font=\small] at (3.0,{5.3-6*0.8}) {$v$};
 \begin{scope}[xshift=6.3cm,yshift=0.3cm]
  \foreach \i/\l in {0/x_1,1/x_2,2/x_3} {
     \fill (\i*2.2,4.4) circle (2.4pt); \node[above,font=\small] at (\i*2.2,4.5) {$\l$};
     \fill (\i*2.2,0) circle (2.4pt);}
  \foreach \i/\l in {0/y_1,1/y_2,2/y_3} {\node[below,font=\small] at (\i*2.2,-0.1) {$\l$};}
  \draw[rounded corners,black!50,dashed] (-0.5,4.0) rectangle (2.7,5.2);
  \node[font=\scriptsize,black!60] at (1.1,5.45) {$B_u$};
  \node[font=\scriptsize,black!60,right] at (4.5,4.75) {$=v$};
  \draw[thick] (0,0) -- (4.4,0);
  \node[font=\scriptsize,right] at (4.6,0) {$\AP_{uv}$, colour $b_u$};
  \foreach \i/\j in {0/1,1/2,2/3} {
    \draw[rounded corners,fill=black!8] ({\i*2.2-0.55},1.45) rectangle ({\i*2.2+0.55},2.95);
    \node[font=\scriptsize] at (\i*2.2,2.2) {$W_{uv,\j}$};
    \draw[black!60] (\i*2.2,4.3) -- (\i*2.2,2.95);
    \draw[black!60] (\i*2.2,1.45) -- (\i*2.2,0.1);
  }
  \node[font=\scriptsize,right,align=left] at (6.1,2.2) {switches\\ for $(x_i,y_i)$};
 \end{scope}
\end{tikzpicture}
\caption{The absorber for one residue class $r$ ($k=3$). Left: a robust
bipartite graph $\Gamma_r$ with $M=2$; for every two-element set
$F'\subseteq F_r$ it has a perfect matching between $U_r$ and $Z_r\cup F'$,
and the thick edge $uv$ belongs to one of these matchings. Right: the gadget
attached to an edge $uv$ of
$\Gamma_r$. If $uv$ is in the chosen matching, the switches absorb
$x_1,x_2,x_3$ and $\AP_{uv}$ is used with the colour $b_u$; otherwise the
switches absorb $y_1,y_2,y_3$.}
\label{fig:absorber}
\end{figure}
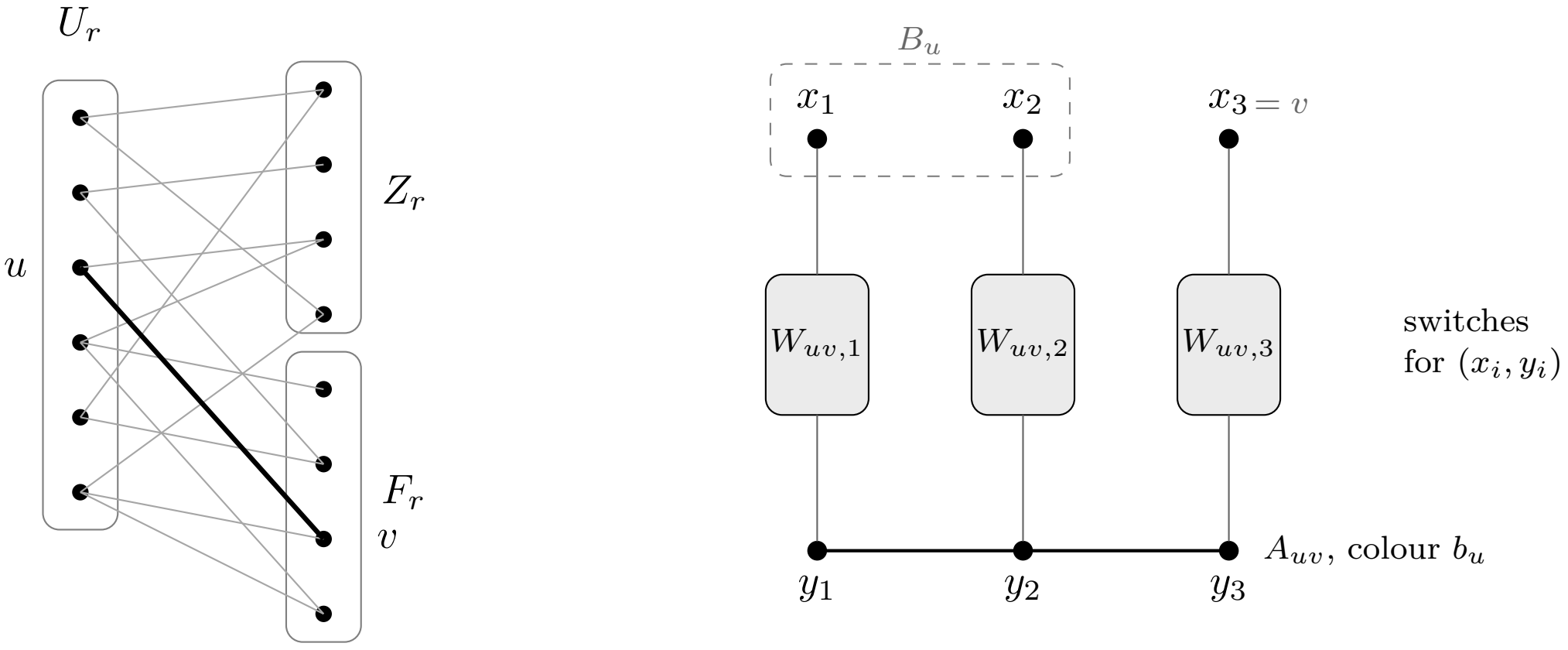

\begin{proof}
For every $r\in\Zk$ take a copy $\Gamma_r$ of the graph of
Lemma~\ref{lem:montgomery} with parts $U_r$ and $Z_r\cup F_r$, where the part
$F$ is identified with the set $F_r$ of points. The vertices of $U_r$ are
just labels. During the construction we keep a set of \emph{used} points,
initially $F$, and a set of used colours, initially $D_0$; every new point is
chosen in $X$ outside the used points, every new colour in $D$ outside the
used colours, and both become used. The construction is as follows (see
Figure~\ref{fig:absorber}).
\begin{enumerate}[(1)]
\item Let $Z_r$ be a set of $2M$ new points of the class $r$.
\item For every $u\in U_r$ choose a set $B_u$ of $k-1$ new points of the
class $r$ and a new colour $b_u$ divisible by $k$.
\item For every edge $uv$ of $\Gamma_r$, with $u\in U_r$ and $v\in Z_r\cup
F_r$, choose a progression $\AP_{uv}=\{y_1,\dots,y_k\}$ of difference $b_u$
consisting of new points. Since $k\mid b_u$, we can and do take it inside the
class $r$. Order $B_u\cup\{v\}$ as $x_1,\dots,x_k$.
\item After all progressions $\AP_{uv}$ have been chosen, choose for every
edge $uv$ and every $i\in[k]$ an $(x_i,y_i)$-switch whose inner set
$W_{uv,i}$ consists of new points and whose two colours are new.
\end{enumerate}
Let $Q$ be the union of all sets $Z_r$, $B_u$, $\AP_{uv}$ and $W_{uv,i}$,
and let $D_1$ consist of all colours $b_u$ and all colours of the switches.

Let $F'\subseteq F$ with $|F'\cap F_r|=M$ for every $r$. By
Lemma~\ref{lem:montgomery}, for every $r$ there is a perfect matching
$\mathcal M_r$ between $U_r$ and $Z_r\cup(F'\cap F_r)$. For every edge $uv$
and every $i\in[k]$ we use the switch of $(x_i,y_i)$ to tile
\begin{itemize}
\item $W_{uv,i}\cup\{y_i\}$ if $uv\notin\mathcal M_r$, and
\item $W_{uv,i}\cup\{x_i\}$ if $uv\in\mathcal M_r$.
\end{itemize}
In addition, for each edge $uv\in\mathcal M_r$ we use the progression
$\AP_{uv}$ exactly once, with the colour $b_u$.
Every switch colour is used exactly once. If $uv\notin\mathcal M_r$, the
points of $\AP_{uv}$ are covered by the switches; if $uv\in\mathcal M_r$,
they are covered by $\AP_{uv}$ itself. Every $u\in U_r$ is matched exactly
once, so the colour $b_u$ is used once and the points of $B_u$ are covered
once. Finally, the points $v\in Z_r\cup F_r$ covered are exactly those
matched by $\mathcal M_r$, that is, the points of $Z_r\cup(F'\cap F_r)$.
Hence we obtain a $D_1$-tiling of $Q\cup F'$.

It remains to check that all choices are possible. The graphs $\Gamma_r$
have $e\le 120kM$ edges in total, so $Q$ consists of $2kM+3kM(k-1)+ke+
(2k-1)ke\le 400k^3M$ points and $D_1$ of $3kM+2ke\le 250k^2M$ colours. With
$F$ and $D_0$, at most $700k^4\lambda N$ points and colours are used at any
time. The points in steps (1) and (2) exist since every class contains at
least $N-k\delta N$ points of $X$, and the colours in step (2) exist since
$D$ contains at least $N/k-1-\delta N$ multiples of $k$. In step (3) there
are at least $\lfloor N/k\rfloor$ progressions of difference $b_u$ with first
term in the class $r$, and every used or missing point excludes at most $k$
of them. In step (4) we apply Lemma~\ref{lem:switch} with $Y$ the set of
used and missing points and $C$ the set of used and missing colours. All
this works if $700k^4\lambda N+2k\delta N\le N/(4k^2)$.
\end{proof}

\subsection{Proof of Theorem~\ref{thm:removed}}
Necessity is Lemma~\ref{lem:necessary}. For sufficiency, let $X$ and $D$ be
as above and construct $R$, $D_0$, the planned progressions $P_d$, the set
$F=R\cup P$, and $Q$, $D_1$ as in Lemmas~\ref{lem:reservoir}
and~\ref{lem:absorber}. Applying Lemma~\ref{lem:absorber} with $F'=R$ and
adding the progressions $P_d$, we see that $(Q\cup F,D_0\cup D_1)$ is
tileable. In particular $|Q\cup F|=k|D_0\cup D_1|$.

\emph{Almost perfect tiling.} Let $V=X\setminus(Q\cup F)$ and
$E=D\setminus(D_0\cup D_1)$. Then $|V|=k|E|$ and
$|E|\ge(1-\delta-700k^4\lambda)N\ge(1-\xi)N$, provided
$700k^4\lambda\le\xi/2$ and $\delta\le\xi/2$. By Lemma~\ref{lem:almost} there
is a family $\mathcal T_1$ of pairwise disjoint progressions in $V$ with
distinct colours from $E$ that covers all points of $V$ except a set $L$ with
$|L|\le\gamma N$. Let $C\subseteq E$ be the set of unused colours; then
$|L|=k|C|$. By Lemma~\ref{lem:necessary},
\[
  \Phi(L,C)=\Phi(X,D)-\Phi(Q\cup F,D_0\cup D_1)-\Phi(V\setminus L,E\setminus C)\in\Lam .
\]

\emph{Covering the leftover.} We now choose new progressions $\AP'_d$ for
certain colours $d$, keeping track of the set $I\subseteq D_0$ of colours of
$D_0$ used so far (initially empty) and of the set $S\subseteq R$ of
reservoir points used so far (initially empty). For every $x\in L$, in turn,
choose a progression in $\mathcal P_x$ whose colour $d$ is not in $I$ and
whose other terms are not in $S$; call it $\AP'_d$, add $d$ to $I$ and add
$\AP'_d\setminus\{x\}$ to $S$. Then, for every $d\in C$, choose a
progression $\AP'_d\in\mathcal Q_{d,0}$ disjoint from $S$, and add it to $S$.
These choices are possible: the members of $\mathcal P_x$ are disjoint apart
from $x$ and have distinct colours, and the members of $\mathcal Q_{d,0}$ are
disjoint, so every point of $S$ and every colour of $I$ excludes at most one
member of each family, and at every stage $|S|+|I|\le 2k|L|\le 2k\gamma N
<c_{\mathrm{res}}N/2$. Let $T=\bigcup_{d\in I}P_d\subseteq P$ be the set of points of the
planned progressions that are no longer needed. Then
$|S|=(k-1)|L|+k|C|=k|L|=|T|$ and, by Lemma~\ref{lem:profileAP},
\[
  \pi(S)-\pi(T)=\sum_{d\in I}\bigl(\pi(\AP'_d)-\pi(P_d)\bigr)
  +\sum_{d\in C}\bigl(\pi(\AP'_d)-u_d\bigr)-\Phi(L,C)\ \in\Lam ,
\]
since every summand lies in $\Lam$.

\emph{Balancing the classes.} By Lemma~\ref{lem:latticefacts}(b) we can write
\[
  \pi(T)-\pi(S)=\sum_{i=1}^{q}\bigl(v_{g_i,a_i}-v_{g_i,b_i}\bigr),\qquad
  q\le C_1(1+2k\gamma N)\le 3kC_1\gamma N .
\]
For $i=1,\dots,q$ in turn, choose a colour $d\in D_0\setminus I$ with $d\equiv
g_i\pmod k$ and $a(d)=b_i$; then $\gcd(d,k)=g_i$ (also when $g_i=k$).
Initially there are $m/k$ such colours, and before step $i$ at most
$|L|+i-1<|L|+q\le 4kC_1\gamma N<m/k$ colours have been added to $I$, by
\eqref{eq:params}. Choose $\AP'_d\in\mathcal Q_{d,a_i}$ disjoint from $S$, add $d$ to
$I$, add $\AP'_d$ to $S$ and $P_d$ to $T$. By Lemma~\ref{lem:profileAP} this
step increases $\pi(S)-\pi(T)$ by
$\pi(\AP'_d)-\pi(P_d)=v_{g_i,a_i}-v_{g_i,b_i}$. At every stage
$|S|+|I|\le 2k(|L|+q)\le 8k^2C_1\gamma N<c_{\mathrm{res}}N/2$ by
\eqref{eq:params}, so the choices are possible as before. At the end
$\pi(S)=\pi(T)$.

\emph{Completing the tiling.} Let $F'=(R\setminus S)\cup T\subseteq F$. Since
$\pi(S)=\pi(T)$, we have $|F'\cap F_r|=M$ for every $r$, so by
Lemma~\ref{lem:absorber} there is a $D_1$-tiling $\mathcal T_2$ of $Q\cup
F'$. Now $X$ is the disjoint union of
\[
  V\setminus L,\quad L\cup S,\quad P\setminus T,\quad Q\cup F',
\]
which are tiled, respectively, by $\mathcal T_1$ (colours $E\setminus C$), by
the progressions $\AP'_d$ (colours $I\cup C$), by the planned progressions
$P_d$ (colours $D_0\setminus I$), and by $\mathcal T_2$ (colours $D_1$).
These colour sets partition $D$. This proves Theorem~\ref{thm:removed}.
\qed

\section{The largest difference, Langford and Skolem sequences}\label{sec:largest}

For a prime $p$ we write $b_s(m)$ for the digit at $p^s$ in the base-$p$
expansion of an integer $m\ge0$. Since $\lfloor m/p^s\rfloor\equiv
b_s(m)\pmod p$, the numbers defined in~\eqref{eq:cps} satisfy
\begin{equation}\label{eq:digits}
  c_{p,s}(m)\equiv b_s(m)-b_{s+1}(m)\ \ (s<a),\qquad
  c_{p,a}(m)\equiv b_a(m)\pmod p .
\end{equation}

\begin{lemma}\label{lem:groups}
Let $D$ be a finite set of positive integers. Then $D$ satisfies \cond{} if
and only if for every prime power $p^a\,\|\,k$ with $a\ge 1$ and every $s\in[a]$
the number of $d\in D$ with $\min(\nu_p(d),a)=s$ is divisible by $p$.
\end{lemma}

\begin{proof}
For $j\le a$ we have $N_{p^j}(D)=\sum_{s=j}^{a}|\{d\in D:\min(\nu_p(d),a)=s\}|$.
\end{proof}

\begin{lemma}\label{lem:Fm}
Let $m\ge n\ge 0$ and $t=m-n$.
\begin{enumerate}[(a)]
\item If some $n$-element subset of $[m]$ satisfies \cond, then $t\ge \beta(m)$.
\item If $t\ge \beta(m)$ and $m\ge kt$, then some $n$-element subset of $[m]$
satisfies \cond.
\end{enumerate}
\end{lemma}

\begin{proof}
(a) Let $D\subseteq[m]$ satisfy \cond{} and let $Y=[m]\setminus D$, so $|Y|=t$.
Fix $p^a\,\|\,k$. By Lemma~\ref{lem:groups}, for every $s\in[a]$ the set $Y$
contains a number of elements $d$ with $\min(\nu_p(d),a)=s$ that is
congruent to $c_{p,s}(m)$ modulo $p$, hence at least $\res{c_{p,s}(m)}{p}$
of them. Summing over $s$ gives $t\ge \beta_p(m)$.

(b) We construct a set $Y=\{y_1,\dots,y_t\}\subseteq[m]$ and put
$D=[m]\setminus Y$. For every prime $p$ with $p^a\,\|\,k$ choose labels
$\sigma_p(i)\in\{0,1,\dots,a\}$ ($i\in[t]$) so that exactly
$\res{c_{p,s}(m)}{p}$ indices receive the label $s$, for each $s\in[a]$; this
is possible because $\beta_p(m)\le t$. By the Chinese remainder theorem choose
$\rho_i\in\Zk$ with $\rho_i\equiv p^{\sigma_p(i)}\pmod{p^a}$ if
$\sigma_p(i)<a$ and $\rho_i\equiv 0\pmod {p^a}$ if $\sigma_p(i)=a$, for every
$p$. Then every $y\equiv\rho_i\pmod k$ satisfies
$\min(\nu_p(y),a)=\sigma_p(i)$ for all $p\mid k$. Every class modulo $k$
contains at least $\lfloor m/k\rfloor\ge t$ elements of $[m]$, so we can
choose distinct $y_i\in[m]$ with $y_i\equiv\rho_i\pmod k$. For every $p$ and
$s$, the number of elements of $D$ with $\min(\nu_p(d),a)=s$ is
$c_{p,s}(m)-\res{c_{p,s}(m)}{p}$, which is divisible by $p$. By
Lemma~\ref{lem:groups}, $D$ satisfies \cond.
\end{proof}

\begin{lemma}\label{lem:Fprops}
Let $p^a\,\|\,k$ with $a\ge1$.
\begin{enumerate}[(i)]
\item $\beta_p(m)\le a(p-1)$ for every $m$, and hence $\beta(m)\le B_k$.
\item $\beta_p(m+1)\le \beta_p(m)+1$ for every $m\ge 0$.
\item $\beta_p(m)=a(p-1)$ whenever $b_s(m)\equiv s-a-1\pmod p$ for all
$s\in[a]$.
\item The function $\beta$ is periodic with period $k\rad(k)$.
\item $\beta(m)=0$ if and only if $[m]$ satisfies \cond, if and only if
$m\bmod p^{a+1}<p$ for every prime power $p^a\,\|\,k$. Every period of the
set $\mathcal Z_k=\{m\ge0:\beta(m)=0\}$ is divisible by $k\rad(k)$.
\end{enumerate}
\end{lemma}

\begin{proof}
(i) is clear. (ii) The number $m+1$ belongs to at most one of the groups
counted by $c_{p,1},\dots,c_{p,a}$, and increasing $c_{p,s}$ by one
increases $\res{c_{p,s}}{p}$ by one or decreases it by $p-1$; in both cases
$\beta_p$ grows by at most one. (iii) By
\eqref{eq:digits}, all the residues $c_{p,s}(m)$ are then congruent to $-1$.
(iv) By~\eqref{eq:digits}, $\beta_p(m)$ depends only on the digits
$b_1(m),\dots,b_a(m)$, hence only on $m$ modulo $p^{a+1}$, and
$k\rad(k)=\prod_{p^a\|k}p^{a+1}$.
(v) By definition $\beta(m)=0$ if and only if $p\mid c_{p,s}(m)$ for all $p$
and $s$, which by Lemma~\ref{lem:groups} means that $[m]$ satisfies \cond,
and by~\eqref{eq:digits} means that $b_1(m)=\dots=b_a(m)=0$, that is,
$m\bmod p^{a+1}<p$, for every $p^a\,\|\,k$. Let $P$ be a period of $\mathcal Z_k$.
By the Chinese remainder theorem, for each $p^a\,\|\,k$ the residues modulo
$p^{a+1}$ of the elements of $\mathcal Z_k$ form the cyclic interval
$\{0,1,\dots,p-1\}$ of $\Z_{p^{a+1}}$, and the translation by $P$ maps this
interval onto itself. Such a translation must fix the unique element of the
interval whose predecessor is not in the interval, namely $0$; hence it is
trivial. Therefore $p^{a+1}\mid P$ for every $p^a\,\|\,k$, and
$k\rad(k)\mid P$.
\end{proof}

\begin{proof}[Proof of Theorems~\ref{thm:johnson} and~\ref{thm:largest}]
By Lemma~\ref{lem:Fprops}(i), $t=B_k$ satisfies $t\ge \beta(n+t)$, so
$t_k(n)\le B_k$, and $t_k$ is periodic with period $k\rad(k)$ by
Lemma~\ref{lem:Fprops}(iv). Moreover $t_k(n)=0$ if and only if
$\beta(n)=0$, so every period of $t_k$ is a period of the set $\mathcal Z_k$ of
Lemma~\ref{lem:Fprops}(v), and hence is divisible by $k\rad(k)$. Thus
$k\rad(k)$ is the least period of $t_k$.

\emph{Lower bound.} Let $D$ be the set of differences of a perfect rhythmic
tiling of $[kn]$ and let $m=\max D$. By Lemma~\ref{lem:Ck} and
Lemma~\ref{lem:necessary}, $D$ satisfies \cond, so $m-n\ge \beta(m)$ by
Lemma~\ref{lem:Fm}(a). Hence $t=m-n$ belongs to the set in the definition
of $t_k(n)$, and $m\ge n+t_k(n)$.

\emph{Upper bound.} Let $t=t_k(n)$ and $m=n+t$. If $n\ge kB_k$, then
$m\ge kt$, and Lemma~\ref{lem:Fm}(b) gives an $n$-element set
$D\subseteq[n+t]$ satisfying \cond. If moreover $B_k\le\varepsilon_kn$ and $n\ge n_1(k)$, then
$D\subseteq[(1+\varepsilon_k)n]$, and Theorem~\ref{thm:main} gives a
$D$-tiling of $[kn]$. Thus $\ell_k(n)\le n+t_k(n)\le n+B_k$ for all large
$n$, which also proves Theorem~\ref{thm:johnson}.

\emph{Sharpness.} Choose $p^a\,\|\,k$ with $a(p-1)=B_k$, and, using
Lemma~\ref{lem:Fprops}(iii), an arbitrarily large $m$ with $\beta_p(m)=B_k$. Let
$n=m-B_k+1$. For $0\le t<B_k$, Lemma~\ref{lem:Fprops}(ii) gives
\[
  \beta(n+t)\ge \beta_p(n+t)\ge \beta_p(m)-(m-n-t)=t+1>t .
\]
Hence $t_k(n)=B_k$. This happens for infinitely many $n$.
\end{proof}

\begin{proof}[Proof of Corollary~\ref{cor:langford}]
The set $D=[\delta,\delta+n-1]$ is contained in $[(1+\varepsilon_k)n]$ when
$\delta\le\varepsilon_kn$, and
$N_{p^j}(D)=\lfloor(\delta+n-1)/p^j\rfloor-\lfloor(\delta-1)/p^j\rfloor$.
So the first statement is Theorem~\ref{thm:main}. For $\delta=1$ the
condition reads $p\mid\lfloor n/p^j\rfloor$ for $1\le j\le a$, that is,
$b_1(n)=\dots=b_a(n)=0$, which means $n\bmod p^{a+1}<p$. For $\delta=2$ the
same argument applies to $n+1$, because $\lfloor 1/p^j\rfloor=0$.
\end{proof}

\begin{proof}[Proof of Corollary~\ref{cor:nordh}]
For $k=2$ the condition \cond{} says that $D$ has an even number of even
elements, so the first statement is the case $k=2$ of Theorem~\ref{thm:main}
(with $\varepsilon=\min(\varepsilon_2,1/4)$). Nordh's density condition holds
automatically for such $D$: if $D\subseteq[(1+\varepsilon)n]$ with
$\varepsilon\le 1/4$ and $m\le n$, then the sum of the $m$ largest elements
of $D$ is at most
\[
  m(1+\varepsilon)n-\binom m2\le m(2n-m),
\]
because $(1+\varepsilon)n-(m-1)/2\le 2n-m$ is equivalent to
$(m+1)/2\le(1-\varepsilon)n$, which holds for $m\le n$ and $n\ge 2$.
\end{proof}

\begin{remark}\label{rem:density}
Nordh's density condition has an analogue for every $k$. If $\{\AP(a_d,d):
d\in D\}$ is a $D$-tiling of $[kn]$ and $D'\subseteq D$ has $m$ elements,
then the first terms of the progressions with differences in $D'$ are $m$
distinct elements of $[kn]$, and so are their last terms. Hence
\begin{equation}\label{eq:density}
  (k-1)\sum_{d\in D'}d=\sum_{d\in D'}\bigl(a_d+(k-1)d\bigr)-\sum_{d\in D'}a_d
  \le m(kn-m).
\end{equation}
In particular $\sum_{d\in D}d\le n^2$ for every perfect rhythmic tiling;
this inequality and related ones are also given by
Chen~\cite[Theorems~8--10]{Che24}. For $k\ge3$ the inequalities
\eqref{eq:density} for all $D'\subseteq D$ are equivalent to the single
inequality $(k-1)\max D\le kn-1$, the case $m=1$. Indeed, if
$d_1>d_2>\dots>d_n$ are the elements of $D$, then $d_j\le d_1-j+1$, so for
$|D'|=m$
\[
  (k-1)\sum_{d\in D'}d\le(k-1)\sum_{j=1}^{m}d_j
  \le m(kn-1)-(k-1)\binom m2\le m(kn-m),
\]
where the last step uses $(k-1)(m-1)/2\ge m-1$. For $k=2$ the last step
fails, and the conditions~\eqref{eq:density} carry more information.
\end{remark}

For $k\ge 3$ there is also a second-moment condition.

\begin{proposition}\label{prop:squares}
Let $k\ge3$, and let $[kn]$ be partitioned into $n$ arithmetic progressions
of length $k$ with differences $d_1,\dots,d_n$, not necessarily distinct.
Then $\sum_{i=1}^n d_i^2\le n^3$, with equality only if $d_1=\dots=d_n=n$.
In particular, $\sum_{d\in D}d^2<n^3$ for the set $D$ of differences of every
perfect rhythmic tiling of $[kn]$ with $n\ge2$.
\end{proposition}

\begin{proof}
Let $\mu=(kn+1)/2$ be the centre of $[kn]$. For an $r$-term progression with
middle $b$ and difference $d$, that is, with terms $b+(i-\frac{r-1}2)d$
($0\le i<r$), we have
\[
  \frac1r\sum_{i=0}^{r-1}\Bigl(b+\bigl(i-\tfrac{r-1}2\bigr)d-\mu\Bigr)^2
  =(b-\mu)^2+\frac{(r^2-1)d^2}{12}.
\]
Let $Y$ be the set of the $(k-2)n$ points of $[kn]$ that are neither the first
nor the last term of their progression. Removing the two end terms does not
move the middle of a progression, so applying the identity with $r=k$ and
$r=k-2$ to every progression and subtracting, we get
\[
  \frac{k-1}3\sum_{i=1}^n d_i^2
  =\frac1k\sum_{x\in[kn]}(x-\mu)^2-\frac1{k-2}\sum_{x\in Y}(x-\mu)^2 .
\]
The first sum on the right equals $kn((kn)^2-1)/12$. The set $Y$ consists of
$(k-2)n$ integers, so the second sum is at least the corresponding sum over
the $(k-2)n$ integers closest to $\mu$, which form the interval
$Y_0=[n+1,(k-1)n]$ centred at $\mu$; this sum equals
$(k-2)n(((k-2)n)^2-1)/12$. Hence
\[
  \frac{k-1}3\sum_{i=1}^n d_i^2\le\frac n{12}\Bigl((kn)^2-\bigl((k-2)n\bigr)^2\Bigr)
  =\frac{k-1}3\,n^3 .
\]
Since $kn$ and $(k-2)n$ have the same parity, $Y_0$ is the only set of
$(k-2)n$ integers minimizing the second sum, so equality forces $Y=Y_0$. Then
every progression has its two end terms in $[n]\cup[(k-1)n+1,kn]$ and an
inner term in $Y_0$ between them, so its first term lies in $[n]$ and its
last term in $[(k-1)n+1,kn]$. Summing the differences of the end terms gives
$(k-1)\sum_i d_i=(k-1)n^2$, so $\sum_id_i=n^2$, and equality in
$\sum_id_i^2\ge(\sum_id_i)^2/n=n^3$ forces all $d_i$ to be equal to $n$.
\end{proof}

For $k=3$, Proposition~\ref{prop:squares} is not implied by the density
conditions. For example, for $n=9$ the set $D=[5,13]$ contains three multiples
of $3$, so it satisfies \cond, and $2\max D=26=kn-1$, so it satisfies all
the inequalities~\eqref{eq:density}. However,
$\sum_{d\in D}d^2=789>729=n^3$, so $D$ is not the set of differences of a
perfect rhythmic tiling of $[27]$. For $k\ge4$ and distinct differences the
proposition gives nothing new: if $(k-1)\max D\le kn-1$, then the $j$-th
largest element of $D$ is at most $(4n-1)/3-j+1$, and summing the squares
gives $\sum_{d\in D}d^2\le n(14n^2+5n-1)/18<n^3$ for $n\ge2$.

\section{Prescribed differences in the shortest interval}\label{sec:shortest}

In this section we prove Theorem~\ref{thm:shortest}. For a prime $p$ with
$p^a\,\|\,k$ and an integer $n\ge0$ put
\[
  t'_{p,s}(n)=\res{-c_{p,s}(n)}{p}\quad(s\in[a]),\qquad
  T_p(n)=\sum_{s=1}^{a}t'_{p,s}(n),\qquad T(n)=\max_{p\mid k}T_p(n)\le B_k .
\]

\begin{lemma}\label{lem:Tupper}
For every $n\ge 0$ we have $h_k(n)\le(k-1)T(n)$. More precisely, let
$g_1,\dots,g_T$ ($T=T(n)$) be divisors of $k$ such that, for every $p^a\,\|\,
k$ and $s\in[a]$, exactly $t'_{p,s}(n)$ of them satisfy
$\min(\nu_p(g_i),a)=s$. Then for all $a_1,\dots,a_T\in\Z$,
\begin{equation}\label{eq:addT}
  \pi([k(n+T)])-\sum_{d=1}^{n}u_d-\sum_{i=1}^{T}v_{g_i,a_i}\in\Lam .
\end{equation}
\end{lemma}

\begin{proof}
Divisors $g_i$ as in the statement exist: as in the proof of
Lemma~\ref{lem:Fm}(b), for every $p^a\,\|\,k$ choose labels
$\sigma_p(i)\in\{0,1,\dots,a\}$ ($i\in[T]$) so that exactly $t'_{p,s}(n)$
indices receive the label $s$, for each $s\in[a]$, and put
$g_i=\prod_{p\mid k}p^{\sigma_p(i)}$. Choose distinct
integers $d_1,\dots,d_T>n$ with $\gcd(d_i,k)=g_i$ (for instance
$d_i\equiv g_i\pmod k$). By Lemma~\ref{lem:groups}, the set
$D'=[n]\cup\{d_1,\dots,d_T\}$ satisfies \cond, since the added elements
complete every group count $c_{p,s}(n)$ to a multiple of $p$. By
Lemma~\ref{lem:Ck}, $(n+T)\ones-\sum_{d\in D'}u_d\in\Lam$. Since
$u_{d_i}=v_{g_i,0}$ and $v_{g_i,0}-v_{g_i,a_i}\in\Lam$, this
gives~\eqref{eq:addT}.

Now let $a_1,\dots,a_T$ be the residues of the last $T$ points
$k(n+T)-T+1,\dots,k(n+T)$, and let $z=\sum_i(v_{g_i,a_i}-e_{a_i})$. Then $z\ge
0$, because $v_{g,a}$ has the entry $g\ge1$ at $a$, and
$\sum_rz_r=(k-1)T$. Removing the last $T$ points of $[k(n+T)]$
from~\eqref{eq:addT} shows that $z$ satisfies~\eqref{eq:hk} with
$h=(k-1)T$.
\end{proof}

\begin{proof}[Proof of Theorem~\ref{thm:shortest}(i)]
Let $\AP(a_1,1),\dots,\AP(a_n,n)$ be pairwise disjoint and contained in
$[\mu]$, $\mu=\mu_k(n)$, and let $H$ be the set of uncovered points of $[\mu]$.
Then $([\mu]\setminus H,[n])$ is tileable, so by Lemma~\ref{lem:necessary}
the vector $z=\pi(H)$ satisfies~\eqref{eq:hk} with $h=|H|=\mu-kn$. Hence
$\mu\ge kn+h_k(n)$.

Conversely, let $h=h_k(n)\le(k-1)B_k$ and let $z$ be as in~\eqref{eq:hk}.
For $n\ge h$ we can choose a set $H\subseteq[kn+h]$ with $\pi(H)=z$. Apply
Theorem~\ref{thm:removed} with $N=n+\lceil h/k\rceil$, $X=[kn+h]\setminus H$
and $D=[n]$. For large $n$ all its assumptions hold, and $\Phi(X,[n])\in\Lam$
by~\eqref{eq:hk}. So $X$ has an $[n]$-tiling, and $\mu_k(n)\le kn+h$.
\end{proof}

\begin{proof}[Proof of Theorem~\ref{thm:shortest}(ii)]
The bound $h_k(n)\le(k-1)B_k$ follows from Lemma~\ref{lem:Tupper}, and
$B_k\le k-1$ because $a(p-1)\le p^a-1$. (In particular, the search
in~\eqref{eq:hk} can be restricted to $0\le h\le(k-1)B_k$.) By definition
$h_k(n)=0$ if and only if $\Phi([kn],[n])\in\Lam$, which by
Lemma~\ref{lem:Ck} happens if and only if $[n]$ satisfies \cond, that is, by
Lemma~\ref{lem:Fprops}(v), if and only if $n\bmod p^{a+1}<p$ for every
$p^a\,\|\,k$. Thus $h_k$, $t_k$ and $\beta$ have the same zero set.

Let $P_k=k\rad(k)=\prod_{p^a\|k}p^{a+1}$. For $p^j\mid k$, every block of
$P_k$ consecutive integers contains exactly $P_k/p^j$ multiples of $p^j$,
and $p$ divides this number. By Lemma~\ref{lem:Ck} applied to
$D=[n+1,n+P_k]$ we get $P_k\ones-\sum_{d=n+1}^{n+P_k}u_d\in\Lam$. Since
$\pi([k(n+P_k)+h])=\pi([kn+h])+P_k\ones$, the condition~\eqref{eq:hk} for
$n+P_k$ and for $n$ coincide, so $P_k$ is a period of $h_k$.

Let $P$ be any period of $h_k$. Then $P$ is a period of the zero set of
$h_k$, which is the set $\mathcal Z_k$ of Lemma~\ref{lem:Fprops}(v), so
$P_k\mid P$.
\end{proof}

\begin{proof}[Proof of Theorem~\ref{thm:shortest}(iii)]
Let $k$ be squarefree. Then $T(n)=\max_{p\mid k}\res{-\lfloor n/p\rfloor}{p}$,
so Lemma~\ref{lem:Tupper} gives the upper bound. For the lower bound fix a
prime $p\mid k$ and let $t=\res{-\lfloor n/p\rfloor}{p}>0$. We show that
$\mu_k(n)\ge kn+(k-1)t$. If $\mu_k(n)>k(n+t)$ there is nothing to prove.
Otherwise take pairwise disjoint progressions with differences $1,\dots,n$
contained in $[\mu_k(n)]$, and regard them as a packing in
$[k(n+t)]\supseteq[\mu_k(n)]$; its last covered point is at most
$\mu_k(n)$. Let $b=\lfloor n/p\rfloor$ and let $x_r$ be the number of those
with difference divisible by $p$ that lie in the class $r$ modulo $p$ (such
a progression lies in a single class). Every other progression has exactly
$k/p$ terms in each class modulo $p$. So the number of uncovered points in
the class $r$ is
\[
  \frac kp(n+t)-\frac kp(n-b)-kx_r=k\Bigl(\frac{b+t}{p}-x_r\Bigr),
\]
a multiple of $k$, since $p\mid b+t$. There are $kt$ uncovered points in
total, so they lie in at most $t$ classes modulo $p$. The last $t+1$ points
of $[k(n+t)]$ lie in $t+1\le p$ distinct classes, so one of them is covered,
and the last covered point is at least $k(n+t)-t=kn+(k-1)t$. Hence
$\mu_k(n)\ge kn+(k-1)T(n)$ for all $n$. By part (i), $h_k(n)\ge(k-1)T(n)$ for
all large $n$. Both $h_k$ and $T$ are periodic in $n$ with period $k^2$ (by
part (ii) and by~\eqref{eq:digits}, respectively; the function $\mu_k$
itself is not periodic), so this inequality holds for all $n$.
\end{proof}

For part (iv) let $k=p^a$, $t_s=t'_{p,s}(n)$ and $T=\sum_st_s$. We define
$R^*=R^*(n)$ as the largest $r\ge0$ for which there exist residues
$\rho_{s,i}\in\Zk$ ($s\in[a]$, $i\in[t_s]$) such that some $r$ consecutive
residues $c+1,c+2,\dots,c+r$ of $\Zk$ all lie in
\[
  \bigcup_{s=1}^{a}\ \bigcup_{i=1}^{t_s}\ \{x\in\Zk:\ x\equiv\rho_{s,i}\pmod{p^s}\}.
\]
This union has at most $\sum_s t_sp^{a-s}\le\sum_s(p-1)p^{a-s}=k-1$
elements, so $R^*\le k-1$. For example, for $k=4$ and $n\equiv4\pmod 8$ we
have $t_1=t_2=1$, the odd residues together with the residue $2$ give
$R^*=3$, and $h_4(n)=8-3=5$.

\begin{proof}[Proof of Theorem~\ref{thm:shortest}(iv)]
\emph{Upper bound.} Choose the residues $\rho_{s,i}$ attaining $R^*$; after a
common translation we may assume that the run of length $R^*$ is
$\{-R^*+1,\dots,-1,0\}$, which is the set of residues of the last $R^*$ points
of $[k(n+T)]$. By Lemma~\ref{lem:Tupper}, with $g_i$ running over the
numbers $p^s$ ($t_s$ times each), the vector $z=\sum_{s,i}v_{p^s,\rho_{s,i}}$
satisfies $\pi([k(n+T)])-z-\sum_{d\le n}u_d\in\Lam$. Its entries are positive
on the run, so subtracting the profile of the last $R^*$ points of
$[k(n+T)]$ from both $z$ and $\pi([k(n+T)])$ gives a nonnegative vector
showing that $h_k(n)\le kT-R^*$.

\emph{Lower bound.} Let $h=h_k(n)\le kT$ and let $z$ satisfy~\eqref{eq:hk}.
Adding the last $kT-h$ points of $[k(n+T)]$ as uncovered points we obtain a
vector $H\ge0$ with $\pi([k(n+T)])-H-\sum_{d\le n}u_d\in\Lam$, whose support
contains the residues of $kT-h$ consecutive integers. Comparing with
Lemma~\ref{lem:Tupper} (with all $\rho=0$) gives
$H-\sum_st_sv_{p^s,0}\in\Lam$. Since $\Lam$ is generated by the vectors
$v_{p^s,x}-v_{p^s,y}$ with $s\in[a]$, we can write
\[
  H=\sum_{s=1}^{a}\ \sum_{x\in\Z_{p^s}}y_{s,x}\,v_{p^s,x},\qquad
  y_{s,x}\in\Z,\quad \sum_{x}y_{s,x}=t_s .
\]
For $s=1,\dots,a-1$ in turn, write $y_{s,x}=pq+b$ with $0\le b<p$, replace
$y_{s,x}$ by $b$ and add $q$ to each of $y_{s+1,x+jp^s}$, $0\le j<p$. By the
identity $p\,v_{p^s,x}=\sum_{j=0}^{p-1}v_{p^{s+1},x+jp^s}$ this does not
change $H$. Afterwards $0\le y_{s,x}\le p-1$ for $s<a$, the sum of all
coefficients is still $T$, and the sum of the coefficients at each level
$s$ is still congruent to $t_s$ modulo $p$. (The division with remainder is
also used when $q<0$; level $s$ loses $pq$ and level $s+1$ gains $pq$.) If
$y_{a,x}<0$ for some $x$, then
\[
  H_x\le\sum_{s=1}^{a-1}(p-1)p^s-p^a=-p<0,
\]
a contradiction. So all coefficients are nonnegative, the sum at each level
$s$ is at least $t_s$, and since the total is $T=\sum_st_s$, it is exactly
$t_s$. Thus the support of $H$ is contained in the union, over all $s$, of
$t_s$ residue classes modulo $p^s$, and so it has at most
$\sum_st_sp^{a-s}\le k-1$ elements. As it
contains the residues of $kT-h$ consecutive integers, we get $kT-h<k$, so
these residues form a run of $kT-h$ consecutive residues of $\Zk$, and by
the definition of $R^*$ we get $kT-h\le R^*$. The argument also covers the
cases $a=1$ and $T=0$.
\end{proof}

\begin{remark}\label{rem:generalD}
The function $h_k$ gives the shortest interval for every set of differences
in the range of Theorem~\ref{thm:main}, whether or not it satisfies \cond.
Let $\varepsilon_k$ be as in the proof of Theorem~\ref{thm:main}, let $n$ be
sufficiently large, and let $D\subseteq[(1+\varepsilon_k)n]$ be an
$n$-element set. Choose an integer $b\ge1$ with
$\lfloor b/p^j\rfloor\equiv N_{p^j}(D)\pmod p$ for every prime power
$p^j\mid k$, $j\ge1$; it exists by the Chinese remainder theorem, since for
every $p^a\,\|\,k$ these conditions prescribe $a$ digits of $b$ in base $p$.
Then the least length of an interval containing pairwise disjoint
progressions $\AP(a_d,d)$, $d\in D$, is $kn+h_k(b)$. Indeed, by (a) and (d)
in the proof of Lemma~\ref{lem:Ck}, for every $h\ge0$ the image of
$\Phi([kn+h],D)$ in $\Z^{\Zk}/\Lam$ is determined by $h$ and by the residues
of the numbers $N_{p^j}(D)$ modulo $p$, so
$\Phi([kn+h],D)-\Phi([kb+h],[b])\in\Lam$. Hence the same vectors $z$ are
admissible for $D$ and in~\eqref{eq:hk} for $b$, and the proof of
Theorem~\ref{thm:shortest}(i) applies with
$N=\lfloor(1+\varepsilon_k)n\rfloor$. For example, for $k=3$ the extra length
is $0$, $4$ or $2$ when $N_3(D)$ is congruent to $0$, $1$ or $2$ modulo $3$.
\end{remark}

\section{Open problems}\label{sec:problems}

\textbf{Small orders.}
Our proof gives an enormous threshold $n_0(k)$ in Theorem~\ref{thm:johnson}.
For $k=3$ perfect tilings exist for $n=5$ and $7\le n\le19$, but not for
$n\in\{2,3,4,6\}$~\cite{OEIS}.

\begin{problem}\label{prob:threshold}
Determine the least $n_0(k)$ such that perfect rhythmic tilings of $[kn]$
exist for all $n\ge n_0(k)$. Is $n_0(3)=7$ and $n_0(4)=15$?
\end{problem}

Motivated by Johnson's question, one may also ask for the smallest
nontrivial ($n\ge2$) perfect tilings with quintuplets and sextuplets. A
simple counting heuristic gives an idea of where to look. A perfect rhythmic
tiling of $[kn]$ consists of an $n$-element set $D$ of differences, each at
most $L=\lfloor(kn-1)/(k-1)\rfloor$, and, for every $d\in D$, one of the
$s_d=kn-(k-1)d$ progressions of difference $d$ contained in $[kn]$, such
that the chosen progressions are pairwise disjoint. If we ignore the
disjointness requirement, the number of such choices is
$e_n(s_1,\dots,s_L)$, where $e_n$ is the $n$-th elementary symmetric
polynomial. Now pretend that the $n$ chosen progressions are independent
uniformly random $k$-element subsets of $[kn]$. Such subsets form a
partition of $[kn]$ with probability
\[
  p_{k,n}=\frac{(kn)!}{(k!)^n\binom{kn}{k}^n},
\]
so the product $e_n(s_1,\dots,s_L)\,p_{k,n}$ is a guess for the number of
perfect tilings of $[kn]$. For $k=3$ and $n=19$ it gives about
$1.2\cdot10^{10}$, while the true number is about
$9.3\cdot10^9$~\cite{OEIS}. The smallest $n\ge2$ for which the guess exceeds
$1$ is $n=37$ for $k=5$ and $n=94$ for $k=6$. Of course, this is only a
heuristic, and it neither proves nor disproves the existence of tilings for
these $n$.

\textbf{Langford sequences.}
Corollary~\ref{cor:langford} proves Levine's conjecture~\cite{Lev68} for all
sufficiently large $n$, but our proof gives no explicit numerical threshold.

\begin{problem}\label{prob:levine}
Prove that $L(3,n)$ exists for every $n\ge 9$ with $n\equiv 0,1,8\pmod 9$,
and that $L(4,n)$ exists for every $n\ge 24$ with $n\equiv 0,7\pmod 8$.
\end{problem}

\textbf{Nordh's conjecture.}
Corollary~\ref{cor:nordh} confirms Nordh's conjecture~\cite{Nor08} only for
sets $D\subseteq[(1+\varepsilon)n]$ with $n$ large. In general the conjecture
remains open: is every $n$-element set $D$ with an even number of even
elements, in which the $m$ largest elements have sum at most $m(2n-m)$ for
every $m\le n$, a perfect Skolem set? For $k\ge3$ the analogous statement,
with \cond{} in place of the parity condition and the density
conditions~\eqref{eq:density}, is false, even for intervals and for
arbitrarily large $n$.

\begin{proposition}\label{prop:nordhfails}
Let $k\ge3$ and $t\ge1$, and put
\[
  n=1+(k-1)k^2t,\qquad M=1+k^3t,\qquad D=[1+k^2t,\,M].
\]
Then $|D|=n$, $D$ satisfies \cond{} and all the density
conditions~\eqref{eq:density}, but $[kn]$ does not even contain two disjoint
progressions with differences $M$ and $M-1$. In particular, $D$ is not the
set of differences of a perfect rhythmic tiling of $[kn]$.
\end{proposition}

\begin{proof}
Clearly $|D|=n$, and $(k-1)M=kn-1$, so the density conditions hold by
Remark~\ref{rem:density}. The first $n-1$ elements of $D$ form an interval
of length $(k-1)k^2t$, which is divisible by $p^{j+1}$ for every prime power
$p^j\mid k$, $j\ge1$, since $p^{j+1}\mid k^2$. Moreover $M$ is coprime to
$k$. Hence $N_{p^j}(D)=(n-1)/p^j$ is divisible by $p$, and $D$ satisfies
\cond.

A progression $\AP(a,M)\subseteq[kn]$ satisfies $a+(k-1)M\le kn$, so $a=1$. A
progression $\AP(a',M-1)\subseteq[kn]$ satisfies
$a'\le kn-(k-1)(M-1)=k$, so $a'\in[k]$. But then its term with index $a'-1$
is
\[
  a'+(a'-1)(M-1)=1+(a'-1)M,
\]
which is also the term with index $a'-1$ of $\AP(1,M)$.
\end{proof}

For instance, for $k=3$ and $t=1$ we get $n=19$ and $D=[10,28]$. Even the
additional bound of Proposition~\ref{prop:squares} does not help. With $n$
and $M$ as above, let $D'=[n-2]\cup\{M-1,M\}$. For every prime power
$p^j\mid k$ we still have $N_{p^j}(D')=(n-1)/p^j$, the
conditions~\eqref{eq:density} hold by Remark~\ref{rem:density}, and
$\sum_{d\in D'}d^2<n^3/3+9n^2/2<n^3$ because $M<3n/2$ and $n\ge19$. But the
same two largest differences preclude a tiling, although $D'$ differs from
$[n]$ in two elements only.

\section*{Declaration of generative AI and AI-assisted technologies}
During the preparation of this work the authors used ChatGPT Astra (OpenAI)
and Claude (Anthropic). Following the authors' idea of adapting the
methodology of Mao, Wang, Wei and Yang~\cite{MWWY}, ChatGPT Astra assisted
in developing the full argument and in the analysis of the literature,
including the paper of Chen~\cite{Che24}, written in Chinese, and Claude
assisted in writing and editing the manuscript and in its final polishing. The authors have checked all
results and proofs and take full responsibility for the content of this
publication.

\section*{Acknowledgements}
Research of the third author partially supported by the AGH University of
Krakow under grant no.~16.16.420.054 and Excellence Initiative -- Research
University AGH University of Krakow, funded by the Polish Ministry of
Science and Higher Education.

\end{document}